\documentclass[11pt,a4paper,reqno]{amsart}
\usepackage[margin=2.5cm]{geometry}
\usepackage{amsmath,amssymb,amsthm}
\usepackage[hidelinks]{hyperref}

\newtheorem{theorem}{Theorem}
\newtheorem{lemma}{Lemma}
\theoremstyle{definition}
\newtheorem*{remark}{Remark}

\newcommand{\R}{\mathbb{R}}
\newcommand{\C}{\mathbb{C}}
\newcommand{\Z}{\mathbb{Z}}
\newcommand{\Sch}{\mathcal{S}}
\newcommand{\cA}{\mathcal{A}}
\newcommand{\cB}{\mathcal{B}}
\newcommand{\cD}{\mathcal{D}}
\newcommand{\cH}{\mathcal{H}}
\newcommand{\cI}{\mathcal{I}}
\newcommand{\cJ}{\mathcal{J}}
\newcommand{\Mnew}{\mathcal{M}_{\mathrm{new}}}
\newcommand{\re}{\operatorname{Re}}

\begin{document}

\title{The logarithmic term in the density bound for Fourier interpolation}

\author{Denis Zelent}
\address{Department of Mathematical Sciences,
Norwegian University of Science and Technology\newline(NTNU),
7491 Trondheim, Norway}
\email{denis.zelent@ntnu.no}
\thanks{The author was supported by Grant 334466 of the
Research Council of Norway.}


\begin{abstract}
A Fourier interpolation formula recovers a function $f$ from its samples and from the samples of its Fourier transform $\hat f$. By a theorem of Kulikov, under mild assumptions such a formula uses at least $4RT-C\log^2(4RT)$ samples in the time-frequency rectangle $[-R,R]\times[-T,T]$, that is, its deficit on this rectangle is at most $C\log^2(4RT)$. We show that the order of the logarithmic term is sharp. Starting from the formula of Radchenko and Viazovska, we construct a Fourier interpolation formula whose deficit along a sequence of squares $[-R,R]\times[-R,R]$ is asymptotic to $(512\pi^2)^{-1}\log^2(4R^2)$. On the other hand, we prove that stable sampling pairs in the Fourier symmetric Sobolev space have deficit at most of order $\log(4RT)$. As a by-product, we obtain that the time-frequency localization operator on the rectangle in this space has at least $4RT-O_\varepsilon(\log(4RT))$ eigenvalues larger than $1-\varepsilon$ for every fixed $0<\varepsilon<1$.
\end{abstract}

\maketitle

\section{Introduction}

A Fourier interpolation formula recovers a function $f$ on $\R$ from the values of $f$ on a set $\Lambda\subset\R$ and the values of its Fourier transform on a set $M\subset\R$, i.e. it is a formula of the form
\begin{equation}\label{eq:formula}
f(x)=\sum_{\lambda\in\Lambda}f(\lambda)\cA_\lambda(x)+\sum_{\mu\in M}\hat f(\mu)\cB_\mu(x),
\end{equation}
where $\hat f(\xi)=\mathcal Ff(\xi)=\int_\R f(x)e^{-2\pi ix\xi}dx$ and the functions $\cA_\lambda$, $\cB_\mu$ do not depend on $f$. A well-known example is the formula of Radchenko and Viazovska \cite{RV}, which for an even Schwartz function $f$ reads
\begin{equation}\label{eq:even}
f(x)=\sum_{n=0}^{\infty}a_n(x)f(\sqrt n)+\sum_{n=0}^{\infty}\hat a_n(x)\hat f(\sqrt n),
\end{equation}
where $a_n$ are certain even Schwartz functions. Together with the formula for odd functions in \cite[Thm.~7]{RV}, it recovers an arbitrary Schwartz function from the values of $f$ and $\hat f$ at the points $\pm\sqrt n$ and the single number $f'(0)+i\hat f'(0)$.

Since the work of Radchenko and Viazovska, many other formulas of this kind have been found. An interpolation formula for radial functions in dimensions $8$ and $24$, which uses the values and the radial derivatives of $f$ and $\hat f$ at the radii $\sqrt{2n}$, was used by Cohn, Kumar, Miller, Radchenko and Viazovska \cite{CKMRV} in their proof of the universal optimality of the $E_8$ and Leech lattices. Stoller \cite{St} extended the formula of Radchenko and Viazovska to higher dimensions. Bondarenko, Radchenko and Seip \cite{BRS} constructed a large family of interpolation formulas for functions analytic in a strip, and in one of them the nodes are given by the nontrivial zeros of the Riemann zeta function and by the logarithms of the positive integers. Ramos and Sousa \cite{RS2} showed that the nodes $\sqrt n$ can be slightly perturbed, see also \cite{CR}. A purely analytic approach to such problems, which does not rely on modular forms, was developed by Ramos and Sousa \cite{RS1} and by Kulikov, Nazarov and Sodin \cite{KNS}. The latter authors introduced the notions of supercritical and subcritical pairs $(\Lambda,M)$, which for $\Lambda=M=\{\pm\sqrt{an}:n\geq0\}$ mean that $a<1$ and $a>1$ respectively, and showed that every supercritical pair carries an interpolation formula of the form \eqref{eq:formula}, while for a subcritical pair the function $f$ is not even determined by its samples. The critical case between these two was studied by Lysen \cite{Ly}. We refer to the survey of Radchenko \cite{R} for more on the recent analytic and number-theoretic constructions of Fourier uniqueness pairs and interpolation formulas, and on their applications.

It is natural to ask how many samples a Fourier interpolation formula must use. For a set $E\subset\R$ let
\[
n_E(R)=\#(E\cap[-R,R]),
\]
so that $n_\Lambda(R)$ is the number of samples of $f$ which \eqref{eq:formula} uses in the time interval $[-R,R]$, and $n_M(T)$ is the number of samples of $\hat f$ which it uses in the frequency interval $[-T,T]$. Thus, $n_\Lambda(R)+n_M(T)$ is the number of samples used in the time-frequency rectangle $[-R,R]\times[-T,T]$, where the samples of $f$ and of $\hat f$ are counted separately. Kulikov \cite[Thm.~1.1]{K} proved that
\begin{equation}\label{eq:kulikov}
n_\Lambda(R)+n_M(T)\geq 4RT-C\log^2(4RT),\qquad R,T>1,
\end{equation}
where the constant $C$ may depend on the formula and where all logarithms are natural. His theorem also allows derivatives of $f$ and $\hat f$ of bounded orders in \eqref{eq:formula}. It assumes that the interpolation formula holds for compactly supported functions $f\in C^L(\R)$ for some finite $L$, that the orders of the derivatives are at most $L$, that $n_M(R)\leq R^L$ for large $R$, and that the functions $\cB_\mu(x)$ grow at most polynomially in $\mu$ and $x$. We will call the difference $4RT-n_\Lambda(R)-n_M(T)$ the \emph{deficit} of the formula on $[-R,R]\times[-T,T]$. In these terms, \eqref{eq:kulikov} says that the deficit is at most $C\log^2(4RT)$.

The main term $4RT$ in \eqref{eq:kulikov} is the area of the rectangle $[-R,R]\times[-T,T]$. By the classical theorem of Landau, Pollak and Slepian \cite{LP,Sl}, this is the approximate dimension of the space of functions which are essentially concentrated on $[-R,R]$ and whose Fourier transforms are essentially concentrated on $[-T,T]$. In this sense, \eqref{eq:kulikov} is a version of the uncertainty principle for Fourier interpolation formulas, see also \cite{BRS}. For the formula of Radchenko and Viazovska we have $n_\Lambda(R)+n_M(T)=2R^2+2T^2+O(1)$, which is equal to $4RT+O(1)$ when $R=T$. This means that the main term $4RT$ in \eqref{eq:kulikov} cannot be improved. In the terminology of \cite{BBRSS}, this formula is of critical density, in contrast to the formulas of \cite{KNS}, for which the left-hand side of \eqref{eq:kulikov} is at least $(4+\varepsilon)RT$ with some $\varepsilon>0$ for all large $R$ and $T$. Let us mention that at the critical density the number of samples alone does not decide whether such a formula exists: it was shown in \cite{BBRSS} that one can remove one point from each of the two sets of nodes of the formula of Radchenko and Viazovska for even functions and add arbitrarily many other points in such a way that the new pair of sets is not even a uniqueness pair for even Schwartz functions. We also refer to \cite{BS} for Fourier-invariant functions with even denser zero sets in a larger class of functions.

The logarithmic term is more delicate. In the proof of \eqref{eq:kulikov} in \cite{K} it comes from the eigenvalues of the time-frequency localization operator of the rectangle, whose eigenfunctions are the prolate spheroidal wave functions \cite{SP}. The proof shows that, up to an additive constant, the number of samples in the rectangle is at least the number of eigenvalues which are close to one. Since the functions $\cB_\mu$ may grow polynomially, close to one means here that the eigenvalue differs from one by at most a negative power of $4RT$. By the estimates of Karnik, Romberg and Davenport \cite{KRD}, there are at least $4RT-C\log^2(4RT)$ such eigenvalues, and this gives \eqref{eq:kulikov}. On the other hand, by the recent estimates of Kulikov \cite[Thm.~1.7]{K2}, there are at most $4RT-c\log^2(4RT)$ of them with some $c>0$, if the power and $4RT$ are large enough, and so this proof cannot give a better error term. For comparison, the number of eigenvalues larger than a fixed number $1-\varepsilon$ is $4RT-O(\log(4RT))$, see \cite{L,L2,LW}. Hence the second logarithm appears only because the eigenvalues have to be so close to one. This explains where the squared logarithm in \eqref{eq:kulikov} comes from, but it does not tell us whether it is really needed, since the proof gives only a lower bound for the number of samples. In fact, in the known examples the deficit is much smaller. For the formula of Radchenko and Viazovska it is bounded from above, and the small perturbations of the nodes $\sqrt n$ considered in \cite{RS2} change the number of samples in a rectangle only by a bounded amount. For the formula of Bondarenko, Radchenko and Seip mentioned above, \eqref{eq:kulikov} corresponds to the bound
\[
N(T)\geq\frac{T}{2\pi}\log\frac{T}{2\pi e}-C\log^2T
\]
for the number $N(T)$ of zeros of the Riemann zeta function with imaginary part between $0$ and $T$, while by the Riemann--von Mangoldt formula the error term here is in fact $O(\log T)$, see \cite{K} and \cite[\S~2.4]{BRS}. This leaves us with the question of whether the squared logarithm in \eqref{eq:kulikov} is necessary. In this paper we show that it is: the exponent two in \eqref{eq:kulikov} is sharp, even if the formula uses only the values of $f$ and $\hat f$ and the functions $\cA_\lambda$, $\cB_\mu$ are bounded uniformly in $x$.

\begin{theorem}\label{thm:main}
There exist locally finite sets $\Lambda,M\subset\R$, bounded continuous functions $\cA_\lambda$, $\cB_\mu$ and constants $C,P>0$ such that
\begin{itemize}
\item the formula \eqref{eq:formula} holds for every $f\in\Sch(\R)$ and for every compactly supported $f\in C^L(\R)$ with an integer $L>P+2$, and the series in \eqref{eq:formula} converge absolutely in the uniform norm,
\item $n_\Lambda(R)+n_M(R)\leq C(1+R)^2$, $\|\cA_\lambda\|_\infty\leq C(1+|\lambda|)^P$ and $\|\cB_\mu\|_\infty\leq C(1+|\mu|)^P$,
\item for $R_j=(2^{j!}+1/4)^{1/2}$ we have
\[
4R_j^2-n_\Lambda(R_j)-n_M(R_j)=\left(\frac{1}{512\pi^2}+o(1)\right)\log^2(4R_j^2),\qquad j\to\infty.
\]
\end{itemize}
\end{theorem}

Note that this formula satisfies the assumptions of Kulikov's theorem (see \cite[Thm.~1.1 and Remark~1.2]{K}) for every integer $L>P+2$: it uses no derivatives, $n_M(R)\leq C(1+R)^2\leq R^L$ for large $R$, and $|\cB_\mu(x)|\leq C(1+|\mu|)^P$ for all $x$. Taking $R=T=R_j$ in \eqref{eq:kulikov}, we see that the term $C\log^2(4RT)$ cannot be replaced by $o(\log^2(4RT))$. It is important here that the sets $\Lambda$, $M$ and the functions $\cA_\lambda$, $\cB_\mu$ do not depend on $j$. We do not claim that the constant $\frac{1}{512\pi^2}$ is optimal, as it only records our choice of nodes.

To prove Theorem~\ref{thm:main}, we first consider Fourier-invariant Schwartz functions, i.e. Schwartz functions $g$ such that $\hat g=g$. For such functions the formula of Radchenko and Viazovska uses only one sample $g(\sqrt n)$ for each integer $n\geq0$. It will be convenient to describe the sample points $\sqrt t$ by their squares $t$. At a large scale $N$ we delete $K$ samples $g(\sqrt a)$, where $a$ are integers slightly smaller than $N$, and we add $K$ new samples $g(\sqrt m)$, where $m$ are half-integers slightly larger than $N$. If $R^2$ lies between the two groups, then the number of samples in $[0,R]$ drops by $K$. To recover the deleted samples from the remaining ones, we need to solve a linear system with $K$ unknowns. By the recent estimates of Berghaus, Bondarenko, Radchenko, Seip and Sun \cite{BBRSS} for the basis functions of the formula, the matrix of this system is close to a Cauchy matrix, and the inverse of a Cauchy matrix is known explicitly. Using this, we show that the inverse of the matrix of the system grows only polynomially in $N$, provided that the distances from $N$ come in about $\log N$ groups with about $\log N$ points in each group. These are the two logarithms in Theorem~\ref{thm:main}.

For a fixed $N$ this construction changes the number of samples only by a bounded amount, which can be absorbed into the constant $C$ in \eqref{eq:kulikov}. We therefore repeat it at the scales $N_j=2^{j!}$. Now each new sample depends on the missing samples from all the scales, and we can no longer invert a finite matrix. However, the scales are so far apart that the contributions of the other blocks are small, and we obtain a bound for each missing sample by a weighted sum of the available data. The Hahn--Banach theorem then turns this inequality into an interpolation formula with fixed coefficients.

Finally, we pass to arbitrary Schwartz functions. Here we start with the formula of Radchenko and Viazovska for arbitrary Schwartz functions, in which we replace the derivatives at the origin by one additional sample. For a Schwartz function $f$ the function $g(x)=f(x)+f(-x)+\hat f(x)+\hat f(-x)$ is Fourier-invariant, and $g(\sqrt t)$ is the sum of the four samples of $f$ and $\hat f$ at the points $\pm\sqrt t$. Therefore, if we delete the single sample $f(\sqrt a)$, then it can be recovered from the value $g(\sqrt a)$ and the three remaining samples, while each new value $g(\sqrt m)$ requires four new samples. If $R^2$ lies between the deleted and the new indices, then the new samples are not counted, and the number of samples in $[-R,R]$ again drops by $K$.

Let us now ask what remains of this phenomenon if the recovery is required to be stable. Kulikov's theorem requires very little of the formula: nothing is assumed about the functions $\cA_\lambda$, and the functions $\cB_\mu$ may grow polynomially. As was pointed out in \cite{K}, the usual way to express that a function can be effectively reconstructed from its samples is to impose the frame property, and \eqref{eq:kulikov} holds under a much weaker assumption. A natural setting for the frame property is the Fourier symmetric Sobolev space $\cH$, which was used by Kulikov, Nazarov and Sodin \cite{KNS} in their study of Fourier uniqueness pairs. It consists of all functions $f\in L^2(\R)$ such that
\[
\|f\|_{\cH}^2=\int_\R|f(x)|^2(1+x^2)dx+\int_\R|\hat f(\xi)|^2(1+\xi^2)d\xi<\infty.
\]
The functions in $\cH$ and their Fourier transforms are continuous, and the norm of the functional $f\mapsto f(x)$ on $\cH$ is comparable to $(1+|x|)^{-1/2}$, see \cite{Z} and Section~\ref{sec:sobolev}. We say that a pair $(\Lambda,M)$ of subsets of $\R$ is a \emph{stable sampling pair} for $\cH$ if there are constants $A,B>0$ such that
\begin{equation}\label{eq:frame}
A\|f\|_{\cH}^2\leq\sum_{\lambda\in\Lambda}(1+|\lambda|)|f(\lambda)|^2+\sum_{\mu\in M}(1+|\mu|)|\hat f(\mu)|^2\leq B\|f\|_{\cH}^2
\end{equation}
for every $f\in\cH$. In other words, the normalized reproducing kernels of $\cH$ at the points of $\Lambda$, together with the inverse Fourier transforms of the normalized reproducing kernels at the points of $M$, form a frame in $\cH$. Such pairs exist: by \cite[Thm.~1.8]{KNS}, the pair $\Lambda=M=\{\pm\sqrt{an}:n\geq0\}$ is a stable sampling pair for $\cH$ for every $0<a<1$, and the same is true for every separated pair which is supercritical in the sense of \cite{KNS} with $p=q=2$. Every stable sampling pair gives rise to an interpolation formula of the form \eqref{eq:formula} which satisfies the assumptions of Kulikov's theorem, and so \eqref{eq:kulikov} holds for it, see Section~\ref{sec:sobolev}. It turns out that in this case the square of the logarithm can be removed.

\begin{theorem}\label{thm:sobolev}
Let $(\Lambda,M)$ be a stable sampling pair for $\cH$. Then there is a constant $C$, depending only on the constants $A$ and $B$ in \eqref{eq:frame}, such that
\[
n_\Lambda(R)+n_M(T)\geq4RT-C\log(4RT),\qquad R,T>1.
\]
\end{theorem}

Theorem~\ref{thm:sobolev} is an analogue of Landau's necessary density condition for sampling in the Paley--Wiener space \cite{L,L2}, in which the error term is also logarithmic. In Landau's theorem the logarithm cannot be removed, see \cite[\S~4]{OS}, and we expect that this is also the case in Theorem~\ref{thm:sobolev}. The proof of Theorem~\ref{thm:sobolev} follows Landau's argument. The functions which are concentrated on the rectangle are obtained from the prolate spheroidal wave functions: we take their linear combinations which vanish at the origin and divide them by $x$. The right-hand inequality in \eqref{eq:frame} allows us to pass from such a function to its samples. As a by-product, we obtain that the time-frequency localization operator on the rectangle $[-R,R]\times[-T,T]$ in the space $\cH$, which was studied in \cite{Z}, has at least $4RT-O(\log(4RT))$ eigenvalues larger than a fixed number $1-\varepsilon$. This improves the error term in \cite[Thm.~1]{Z}, see the remark at the end of Section~\ref{sec:sobolev}.

Note that the pair $(\Lambda,M)$ from Theorem~\ref{thm:main} is not a stable sampling pair for $\cH$, since its deficit on the squares $[-R_j,R_j]\times[-R_j,R_j]$ is of order $\log^2(4R_j^2)$. We arrive at the following picture. For interpolation formulas with polynomially bounded functions $\cA_\lambda$, $\cB_\mu$ the largest possible deficit is of order $\log^2(4RT)$, by Kulikov's theorem and Theorem~\ref{thm:main}, while for stable sampling pairs the deficit is at most of order $\log(4RT)$. The difference between the proofs of Kulikov's theorem and of Theorem~\ref{thm:sobolev} is that, in order to compensate for the polynomial losses in Kulikov's argument, one needs eigenvalues which differ from one by at most a negative power of $4RT$, whereas in the proof of Theorem~\ref{thm:sobolev} it suffices to consider eigenvalues larger than $1-\varepsilon$ for some fixed $\varepsilon>0$.

The paper is organized as follows. In Section~\ref{sec:missing}, we derive an equation for the missing samples of a Fourier-invariant function. In Section~\ref{sec:one}, we study the recovery of the missing samples across one boundary. In Section~\ref{sec:many}, we turn our attention to infinitely many boundaries and recover the missing samples by means of the Hahn--Banach theorem. In Section~\ref{sec:proof1}, we pass to arbitrary Schwartz functions and prove Theorem~\ref{thm:main}. Finally, in Section~\ref{sec:sobolev}, we turn to stable sampling in the Fourier symmetric Sobolev space and prove Theorem~\ref{thm:sobolev}.

\section{The missing samples}\label{sec:missing}

In this section and in the next two sections, we consider only Fourier-invariant Schwartz functions, i.e. Schwartz functions $g$ such that $\hat g=g$. Such a function is even, since the Fourier transform of $\hat g$ is $g(-x)$. Hence we can apply \eqref{eq:even} to $g$, and since $\hat g=g$, the two sums in \eqref{eq:even} combine into one. Namely, for every Fourier-invariant Schwartz function $g$ we have
\begin{equation}\label{eq:invariant}
g(x)=\sum_{n=0}^{\infty}g(\sqrt n)b_n(x),
\end{equation}
where $b_n=b_n^+=a_n+\hat a_n$ are the Fourier-invariant basis functions of \cite{RV}. The formula \eqref{eq:even} is stated in \cite{RV} for real-valued functions, but since both sides are complex linear in $f$, it holds for complex-valued functions as well. We also recall that $b_n(\sqrt k)=\delta_{n,k}$ for all integers $n,k\geq0$, see \cite[Prop.~1]{RV} and \cite[\S~2.2]{BBRSS}.

We will delete some of the samples $g(\sqrt a)$, where $a$ is a positive integer, and add new samples $g(\sqrt m)$, where $m>0$ is not an integer. Let $\cD$ be the set of the indices $a$ of the deleted samples. Evaluating \eqref{eq:invariant} at the point $\sqrt m$ and moving all the terms with the remaining samples to the left-hand side, we obtain
\begin{equation}\label{eq:missing}
y(m):=g(\sqrt m)-\sum_{n\notin\cD}g(\sqrt n)b_n(\sqrt m)=\sum_{a\in\cD}b_a(\sqrt m)g(\sqrt a),
\end{equation}
where the first sum is taken over all integers $n\geq0$ which do not belong to $\cD$. The left-hand side of \eqref{eq:missing} uses only the available samples, while the right-hand side contains exactly the missing ones.

To see how \eqref{eq:missing} is used, consider the simplest example: we delete only the sample $g(\sqrt7)$ and add the new sample $g(\sqrt{7.5})$, i.e. $\cD=\{7\}$ and $m=7.5$. Then \eqref{eq:missing} reads
\[
g(\sqrt{7.5})-\sum_{n\neq7}g(\sqrt n)b_n(\sqrt{7.5})=b_7(\sqrt{7.5})g(\sqrt7).
\]
If $b_7(\sqrt{7.5})\neq0$, then dividing by this number we recover the missing sample $g(\sqrt7)$ from the available ones. Substituting the result into the term $g(\sqrt7)b_7(x)$ of \eqref{eq:invariant}, we obtain
\[
g(x)=\sum_{n\neq7}g(\sqrt n)\left(b_n(x)-\frac{b_n(\sqrt{7.5})}{b_7(\sqrt{7.5})}\,b_7(x)\right)+g(\sqrt{7.5})\,\frac{b_7(x)}{b_7(\sqrt{7.5})}.
\]
This is again an interpolation formula for Fourier-invariant Schwartz functions, in which the sample $g(\sqrt7)$ is replaced by the sample $g(\sqrt{7.5})$. Note that the functions in this formula have the same property as the functions $b_n$: each of them is equal to one at its own node and vanishes at all the other nodes of the new formula. In what follows we delete many samples at once. Then, in place of one division, we have to solve a system of linear equations for the missing samples, and the main difficulty is to control the inverse of its matrix.

To work with \eqref{eq:missing}, we need some estimates for the functions $b_n$. First, we have
\begin{equation}\label{eq:global}
|b_n(x)|\leq C(1+n)^2,\qquad |b_n(x)|\leq C(1+n)^\gamma(1+|x|)^{-8}
\end{equation}
for some fixed $\gamma\geq4$. The first estimate is \cite[Thm.~4]{RV}, and the second one follows from the proof of \cite[Thm.~2]{RV}, where it is shown that every fixed Schwartz seminorm of $b_n$ grows at most polynomially in $n$. In particular, since the samples $g(\sqrt n)$ decay rapidly, the series in \eqref{eq:invariant} converges absolutely in the uniform norm, and all the series in \eqref{eq:missing} converge absolutely, even if infinitely many samples are missing. Second, near its own node the function $b_n$ is close to the sinc function. Namely, by \cite[Thm.~1.2]{BBRSS}, for $n\geq1$ and non-integer $n<t\leq n+\sqrt n$ we have
\[
\frac{b_n(\sqrt t)}{\sin\pi(t-n)}=\frac{1}{2\pi\sqrt n(\sqrt t-\sqrt n)}+O(n^{-1/2}).
\]
Since
\[
\frac{1}{2\sqrt n(\sqrt t-\sqrt n)}=\frac{1}{t-n}+\frac{1}{2\sqrt n(\sqrt t+\sqrt n)}=\frac{1}{t-n}+O(n^{-1}),
\]
this gives
\begin{equation}\label{eq:local}
b_n(\sqrt t)=\frac{\sin\pi(t-n)}{\pi(t-n)}+O(n^{-1/2}),\qquad n<t\leq n+\sqrt n.
\end{equation}
We will use \eqref{eq:local} to solve \eqref{eq:missing} for one block of missing samples, and \eqref{eq:global} to separate different blocks.

\section{Recovery across one boundary}\label{sec:one}

In this section, we assume that only one block of samples is deleted, i.e. $\cD=\{a_0,\dots,a_{K-1}\}$, where all $a_l$ are slightly smaller than a large integer $N$. Evaluating \eqref{eq:missing} at $K$ new indices $m_0,\dots,m_{K-1}$, we obtain the linear system
\begin{equation}\label{eq:system}
y=D_Nc,\qquad (D_N)_{il}=b_{a_l}(\sqrt{m_i}),
\end{equation}
where $c_l=g(\sqrt{a_l})$ and $y_i=y(m_i)$. Here the row $i$ corresponds to a measurement and the column $l$ describes the effect of the missing sample $c_l$. We want to choose the indices $a_l$ and $m_i$ in such a way that $D_N$ is invertible and the norm of its inverse is bounded by a fixed power of $N$. Such a loss is compatible with the rapid decay of the samples of Schwartz functions. Here and in what follows, $\|\cdot\|_\infty$ denotes the maximum norm of a vector, the corresponding matrix norm $\|U\|_\infty=\max_i\sum_l|U_{il}|$, and the uniform norm of a function.

Note that we cannot take $m$ to be one of the remaining integers, since then $b_{a_l}(\sqrt m)=0$ for all $l$. We will use half-integers instead. For even positive integers $d_i$ let
\[
a_i=N-d_i,\qquad m_i=N+d_i+\frac12.
\]
Then $m_i-a_l=d_i+d_l+\frac12$, and since $d_i+d_l$ is an even integer, we have $\sin\pi(m_i-a_l)=1$. Therefore, if $a_l\geq N/2$ and $m_i-a_l\leq\sqrt{a_l}$ for all $i,l$, then by \eqref{eq:local}
\begin{equation}\label{eq:cauchymodel}
(D_N)_{il}=\frac{1}{\pi(d_i+d_l+\frac12)}+O(N^{-1/2}).
\end{equation}
This leads us to consider the Cauchy matrix $G$ with entries
\[
G_{il}=\frac{1}{d_i+d_l+\frac12},
\]
whose form suggests how the distances $d_i$ should be chosen. If two distances are close to each other, then the corresponding columns of $G$ are almost equal. On the other hand, if we double the distance at each step, then the columns are well separated, but there is room for only $O(\log N)$ points. We therefore take several points before each doubling. For example, with three points in each group, the distances are
\[
6,8,10,\quad 12,16,20,\quad 24,32,40,\quad\dots
\]
More precisely, for a large integer $N$ let
\begin{equation}\label{eq:size}
K=\left\lfloor\frac{(\log N)^2}{512\pi^2}\right\rfloor,\qquad p=\left\lceil\frac{\log N}{32\pi^2}\right\rceil,
\end{equation}
and for $0\leq i<K$ write $i=\nu p+s$ with $0\leq s<p$ and set
\begin{equation}\label{eq:nodes}
d_i=2^{\nu+1}(p+s).
\end{equation}
Here $\nu$ is the number of the group and $s$ is the position in the group. There are about $\log N$ groups with about $\log N$ points in each of them, which are the two logarithms in Theorem~\ref{thm:main}. We begin with the following lemma.

\begin{lemma}\label{lem:nodes}
Let $N$ be sufficiently large and let $d_i$ be given by \eqref{eq:size} and \eqref{eq:nodes}. Then $d_i$ are distinct even positive integers with $d_i+\frac12\leq N^{1/16}$, and
\begin{equation}\label{eq:gaps}
\log\Bigl(d_{i+1}+\frac14\Bigr)-\log\Bigl(d_i+\frac14\Bigr)\geq\frac{1}{3p},\qquad 0\leq i<K-1.
\end{equation}
\end{lemma}

\begin{proof}
By \eqref{eq:nodes}, each $d_i$ is the product of $2^{\nu+1}$ and the positive integer $p+s$, and so it is an even positive integer. In particular, $d_0=2p$. In the group $\nu$ consecutive distances differ by $2^{\nu+1}$, and the same is true for the last distance $2^{\nu+1}(2p-1)$ of the group $\nu$ and the first distance $2^{\nu+2}p$ of the group $\nu+1$. Thus, $d_i$ increase with $i$, and in particular they are distinct. Since $K\leq\frac{(\log N)^2}{512\pi^2}$ and $p\geq\frac{\log N}{32\pi^2}$, we have $K/p\leq\frac{\log N}{16}$, and so $\nu<\frac{\log N}{16}$ for every group. Hence $2^\nu<N^{\frac{\log 2}{16}}$ and
\[
d_i<2^{\nu+1}\cdot 2p\leq 4pN^{\frac{\log 2}{16}}.
\]
Since $\log2<1$ and $p=O(\log N)$, this gives $d_i+\frac12\leq N^{1/16}$ for large $N$. Finally, we have $d_{i+1}-d_i=2^{\nu+1}$ and $d_i+\frac14<2^{\nu+1}\cdot2p$, as $d_i\leq2^{\nu+1}(2p-1)$, and so
\[
\log\Bigl(d_{i+1}+\frac14\Bigr)-\log\Bigl(d_i+\frac14\Bigr)=\log\left(1+\frac{2^{\nu+1}}{d_i+\frac14}\right)\geq\log\left(1+\frac{1}{2p}\right)\geq\frac{1}{2p+1}\geq\frac{1}{3p},
\]
which concludes the proof.
\end{proof}

Next, we estimate the inverse of the Cauchy matrix. The inverse of a matrix of this form is known explicitly, see \cite[Thm.~1]{Sc}, and in particular its diagonal entries are given by \eqref{eq:diag} below. For the convenience of the reader, we include a short proof by partial fractions. The following lemma holds for arbitrary distances.

\begin{lemma}\label{lem:cauchy}
Let $0<d_0<d_1<\dots<d_{K-1}$ be arbitrary numbers and let $G$ be the $K\times K$ matrix with entries $G_{il}=\frac{1}{d_i+d_l+\frac12}$. Then $G$ is invertible and
\begin{equation}\label{eq:diag}
(G^{-1})_{ii}=\Bigl(2d_i+\frac12\Bigr)\prod_{l\neq i}\left(\frac{d_i+d_l+\frac12}{d_i-d_l}\right)^2.
\end{equation}
If, in addition, $\log(d_{i+1}+\frac14)-\log(d_i+\frac14)\geq\delta$ for some $\delta>0$ and all $0\leq i<K-1$, then
\begin{equation}\label{eq:Gnorm}
\|G^{-1}\|_\infty\leq K\Bigl(2d_{K-1}+\frac12\Bigr)e^{\pi^2/\delta}.
\end{equation}
\end{lemma}

\begin{proof}
We first show that $G$ is positive definite. Since
\[
G_{il}=\frac{1}{d_i+d_l+\frac12}=\int_0^\infty e^{-(d_i+\frac14)t}e^{-(d_l+\frac14)t}dt,
\]
for any real numbers $x_0,\dots,x_{K-1}$ we have
\[
\sum_{i,l}G_{il}x_ix_l=\int_0^\infty\Bigl(\sum_lx_le^{-(d_l+\frac14)t}\Bigr)^2dt.
\]
The exponential functions $e^{-(d_l+\frac14)t}$ have different exponents, and so they are linearly independent. Therefore, the right-hand side is positive unless all $x_l$ are equal to zero. This means that the symmetric matrix $G$ is positive definite. In particular, $G$ is invertible and $G^{-1}$ is positive definite as well.

Now, fix $i$ and consider the rational function
\[
L_i(z)=\frac{2d_i+\frac12}{z+d_i+\frac14}\prod_{l\neq i}\left(\frac{d_i+d_l+\frac12}{d_i-d_l}\cdot\frac{z-d_l-\frac14}{z+d_l+\frac14}\right).
\]
At the point $z=d_i+\frac14$ the first fraction and every factor of the product are equal to one, and at the point $z=d_j+\frac14$ with $j\neq i$ the factor with $l=j$ vanishes. Thus,
\[
L_i\Bigl(d_j+\frac14\Bigr)=\delta_{i,j},\qquad 0\leq j<K.
\]
Moreover, the numerator of $L_i$ has degree $K-1$, and its denominator $\prod_l(z+d_l+\frac14)$ has degree $K$ and $K$ different roots. Thus, by partial fractions, there are numbers $\alpha_0,\dots,\alpha_{K-1}$ such that
\begin{equation}\label{eq:partial}
L_i(z)=\sum_l\frac{\alpha_l}{z+d_l+\frac14}.
\end{equation}
Let $\alpha$ be the vector with the entries $\alpha_l$. Evaluating \eqref{eq:partial} at the points $d_j+\frac14$, we get
\[
(G\alpha)_j=\sum_l\frac{\alpha_l}{d_j+d_l+\frac12}=L_i\Bigl(d_j+\frac14\Bigr)=\delta_{i,j},\qquad 0\leq j<K,
\]
i.e. $G\alpha=e_i$, where $e_i$ is the $i$th coordinate vector. Hence $\alpha=G^{-1}e_i$ is the $i$th column of $G^{-1}$, and so $(G^{-1})_{ii}=\alpha_i$.

To find $\alpha_i$, we multiply \eqref{eq:partial} by $z+d_i+\frac14$ and let $z\to-d_i-\frac14$. On the right-hand side, the term with $l=i$ is equal to $\alpha_i$ and all the other terms tend to zero. On the left-hand side, the factor $z+d_i+\frac14$ cancels the denominator of the first fraction of $L_i$, and for $z=-d_i-\frac14$ we have
\[
\frac{z-d_l-\frac14}{z+d_l+\frac14}=\frac{-d_i-d_l-\frac12}{d_l-d_i}=\frac{d_i+d_l+\frac12}{d_i-d_l},\qquad l\neq i.
\]
Thus,
\[
(G^{-1})_{ii}=\alpha_i=\Bigl(2d_i+\frac12\Bigr)\prod_{l\neq i}\left(\frac{d_i+d_l+\frac12}{d_i-d_l}\right)^2,
\]
which is \eqref{eq:diag}.

Next, recall that $G^{-1}$ is positive definite, so that $x^TG^{-1}y$ is an inner product of the vectors $x,y\in\R^K$. The Cauchy--Schwarz inequality for this inner product and the coordinate vectors $e_i$, $e_l$ gives $|(G^{-1})_{il}|^2\leq(G^{-1})_{ii}(G^{-1})_{ll}$, and so the absolute value of every entry of $G^{-1}$ is at most its largest diagonal entry. As each row has $K$ entries, we get
\begin{equation}\label{eq:Ginverse}
\|G^{-1}\|_\infty\leq K\max_i\,(G^{-1})_{ii}.
\end{equation}

It remains to estimate the product in \eqref{eq:diag} under the additional assumption. Let $l\neq i$ and $r=|l-i|$. Since the fraction $\frac{d_i+d_l+\frac12}{|d_i-d_l|}$ does not change if we interchange $i$ and $l$, we may assume that $i<l$. Adding the assumption for the indices $i,i+1,\dots,l-1$, we get $\log(d_l+\frac14)-\log(d_i+\frac14)\geq r\delta$, i.e. $d_l+\frac14\geq e^{r\delta}(d_i+\frac14)$. Hence $d_l-d_i\geq(e^{r\delta}-1)(d_i+\frac14)$, and so
\[
\frac{d_i+d_l+\frac12}{d_l-d_i}=1+\frac{2(d_i+\frac14)}{d_l-d_i}\leq1+\frac{2}{e^{r\delta}-1}=\frac{1+e^{-r\delta}}{1-e^{-r\delta}}.
\]
For a fixed $i$ there are at most two indices $l$ with $|l-i|=r$, and therefore
\begin{align*}
\log\prod_{l\neq i}\frac{d_i+d_l+\frac12}{|d_i-d_l|}&\leq2\sum_{r=1}^{\infty}\log\frac{1+e^{-r\delta}}{1-e^{-r\delta}}=4\sum_{r=1}^{\infty}\,\sum_{k\geq1,\,k\text{ odd}}\frac{e^{-kr\delta}}{k}\\
&=4\sum_{k\geq1,\,k\text{ odd}}\frac{1}{k(e^{k\delta}-1)}\leq\frac4\delta\sum_{k\geq1,\,k\text{ odd}}\frac{1}{k^2}=\frac{\pi^2}{2\delta}.
\end{align*}
Here we first used the power series $\log\frac{1+q}{1-q}=2\sum_{k\geq1,\,k\text{ odd}}\frac{q^k}{k}$ with $q=e^{-r\delta}$, then we summed the geometric series $\sum_{r\geq1}e^{-kr\delta}=\frac{1}{e^{k\delta}-1}$, then we used the inequality $e^{k\delta}-1\geq k\delta$, and finally we used that the sum of $\frac{1}{k^2}$ over the odd $k$ is equal to $(1-\frac14)\frac{\pi^2}{6}=\frac{\pi^2}{8}$. The product in \eqref{eq:diag} is the square of the product on the left-hand side, and so it is at most $e^{\pi^2/\delta}$ for every $i$. Since $2d_i+\frac12\leq2d_{K-1}+\frac12$, the bound \eqref{eq:Gnorm} follows from \eqref{eq:Ginverse}.
\end{proof}

\begin{remark}
The identity \eqref{eq:diag} has a natural interpretation in the Hardy space $H^2$ of the right half-plane $\{z:\re z>0\}$ with the norm $\|F\|^2=\frac{1}{2\pi}\int_\R|F(it)|^2dt$. Indeed, for every $u>0$ the function $\frac{1}{z+u}$ is the reproducing kernel of this space at the point $u$, see e.g. \cite[Ch.~II]{Ga}, and so $G$ is the Gram matrix of the reproducing kernels at the points $d_l+\frac14$. Moreover, $\prod_{l\neq i}\frac{z-d_l-\frac14}{z+d_l+\frac14}$ is the Blaschke product with zeros at the points $d_l+\frac14$, $l\neq i$, and the product in \eqref{eq:diag} is the reciprocal of the square of its value at the point $d_i+\frac14$. Consequently, the quantity which governs our estimate of $G^{-1}$ is the smallest of the numbers $\prod_{l\neq i}\frac{|d_i-d_l|}{d_i+d_l+\frac12}$, $0\leq i<K$, i.e. the constant in Carleson's condition for the points $d_i+\frac14$, see \cite[Ch.~VII]{Ga}. A similar identity for the inverse of the Gram matrix of the normalized reproducing kernels of the Hardy space of the unit disk can be found in \cite[eq.~(2.1)]{GMPW}.
\end{remark}

\begin{remark}
For the Cauchy matrix $G$, the identity \eqref{eq:diag} explains why we use several scales of distances. Indeed, if $u>v>0$ and $u\leq2v$, then $u-v\leq v$, and so
\[
\frac{u+v}{u-v}=1+\frac{2v}{u-v}\geq3.
\]
Thus, if the numbers $d_i+\frac14$ and $d_l+\frac14$ lie in the same interval $[x,2x]$, then the corresponding factor of the product in \eqref{eq:diag} is at least $9$, while all the other factors are larger than one. Therefore, if $r$ of the numbers $d_l+\frac14$ lie in an interval $[x,2x]$, then for each of them
\[
(G^{-1})_{ii}\geq\Bigl(2d_i+\frac12\Bigr)9^{r-1}.
\]
Since $\|G^{-1}\|_\infty\geq(G^{-1})_{ii}$, a bound for $\|G^{-1}\|_\infty$ by a fixed power of $N$ allows only $O(\log N)$ of the numbers $d_l+\frac14$ in each such interval. The numbers $1\leq d_l+\frac14\leq N$ are covered by $O(\log N)$ intervals of the form $[2^k,2^{k+1}]$, and so there can be only $O(\log^2N)$ of them altogether. In this sense, about $\log N$ groups with about $\log N$ points in each of them is the best we can do with this method.
\end{remark}

Having obtained the bound for the Cauchy matrix, we can now turn our attention to the matrix $D_N$.

\begin{theorem}\label{thm:block}
Let $N$ be sufficiently large and let $a_i=N-d_i$, $m_i=N+d_i+\frac12$, where $d_i$ are given by \eqref{eq:size} and \eqref{eq:nodes}. Then the matrix $D_N$ from \eqref{eq:system} is invertible and
\[
\|D_N^{-1}\|_\infty\leq N^{1/4}.
\]
\end{theorem}

\begin{proof}
By Lemma~\ref{lem:nodes} we have $a_l\geq N-N^{1/16}\geq N/2$ and
\[
m_i-a_l=d_i+d_l+\frac12\leq2N^{1/16}\leq\sqrt{N/2}\leq\sqrt{a_l}.
\]
It follows that \eqref{eq:cauchymodel} holds, and summing the errors along a row we get
\[
D_N=\frac1\pi G+E,\qquad\|E\|_\infty\leq CKN^{-1/2}.
\]
By \eqref{eq:gaps}, we can apply Lemma~\ref{lem:cauchy} with $\delta=\frac{1}{3p}$, and $2d_{K-1}+\frac12\leq2N^{1/16}$ by Lemma~\ref{lem:nodes}. Since $p\leq\frac{\log N}{32\pi^2}+1$, we have $e^{\pi^2/\delta}=e^{3\pi^2p}\leq e^{3\pi^2}N^{3/32}$, and so
\[
\|G^{-1}\|_\infty\leq2KN^{1/16}e^{3\pi^2p}\leq2e^{3\pi^2}KN^{5/32}.
\]
Now, $\pi G^{-1}D_N=I+\pi G^{-1}E$ and
\[
\|\pi G^{-1}E\|_\infty\leq 2\pi e^{3\pi^2}KN^{5/32}\cdot CKN^{-1/2}\leq CK^2N^{-11/32}\leq\frac12
\]
for large $N$, as $K=O(\log^2N)$. Hence for any vector $x$
\[
\|\pi G^{-1}D_Nx\|_\infty\geq\|x\|_\infty-\|\pi G^{-1}Ex\|_\infty\geq\frac12\|x\|_\infty.
\]
This means that $D_N$ is injective, and therefore invertible. Moreover, taking $x=D_N^{-1}y$ we get $\|D_N^{-1}y\|_\infty\leq2\pi\|G^{-1}y\|_\infty$ for any vector $y$, and so
\[
\|D_N^{-1}\|_\infty\leq2\pi\|G^{-1}\|_\infty\leq4\pi e^{3\pi^2}KN^{5/32}.
\]
Since $K=O(\log^2N)$, the right-hand side is at most $N^{1/4}$ for large $N$, which concludes the proof.
\end{proof}

Note that the exponent $\frac14$ in Theorem~\ref{thm:block} is chosen for convenience: in the next section we will only use that $\|D_N^{-1}\|_\infty$ is at most a power of $N$ with an exponent smaller than one.

\section{Recovery across infinitely many boundaries}\label{sec:many}

For one block of missing samples we inverted a matrix. For infinitely many blocks we will need only an inequality: we will show that each missing sample is controlled by the samples which we keep. To see what changes when there is more than one block, suppose for a moment that two blocks of samples, $c_1$ and $c_2$, are missing. Then \eqref{eq:missing} gives
\[
y_1=D_{11}c_1+D_{12}c_2,\qquad y_2=D_{21}c_1+D_{22}c_2,
\]
where $y_j$ is the vector of the values $y(m)$ at the new indices of the block $j$, and the matrix $D_{jk}$ describes how the missing samples of the block $k$ contribute to the measurements of the block $j$. Applying the inverse of $D_{11}$ to the first equation we get
\[
D_{11}^{-1}y_1=c_1+D_{11}^{-1}D_{12}c_2.
\]
This means that, if we ignore the second block and compute $D_{11}^{-1}y_1$, we make the error $D_{11}^{-1}D_{12}c_2$. For infinitely many blocks the error is a sum of such terms, and we will choose the scales so far apart that this sum is small.

Consider the scales
\[
N_j=2^{j!},\qquad j\geq J,
\]
where $J$ will be chosen sufficiently large, and apply the construction of Section~\ref{sec:one} with $N=N_j$ for every $j\geq J$. We denote by $K_j$ the corresponding number $K$, by $a_{jl}$ the deleted indices and by $m_{ji}$ the new indices, where $0\leq i,l<K_j$. By Lemma~\ref{lem:nodes}, all the indices of the block $j$ lie in the interval $[N_j-N_j^{1/16},N_j+N_j^{1/16}]$, and since $N_{j+1}=N_j^{j+1}$, the blocks are disjoint. Let
\[
\cD=\{a_{jl}:j\geq J,\ 0\leq l<K_j\},\qquad\Mnew=\{m_{ji}:j\geq J,\ 0\leq i<K_j\}.
\]
Recall that $g$ is a Fourier-invariant Schwartz function and that $y(m)$ is defined by \eqref{eq:missing}, now with this set $\cD$. For $j,k\geq J$ let
\[
c_j=\left(g(\sqrt{a_{jl}})\right)_l,\qquad y_j=\left(y(m_{ji})\right)_i,\qquad D_{jk}=\left(b_{a_{kl}}(\sqrt{m_{ji}})\right)_{i,l},
\]
so that $c_j$ is the vector of the missing samples of $g$ in the block $j$ and $y_j$ is the vector of the values of $y$ at the new indices of this block. With this notation, \eqref{eq:missing} reads $y_j=\sum_{k\geq J}D_{jk}c_k$. By Theorem~\ref{thm:block}, the matrix $D_{jj}$ is invertible and $\|D_{jj}^{-1}\|_\infty\leq N_j^{1/4}$. Applying $D_{jj}^{-1}$ to the $j$th equation we get
\begin{equation}\label{eq:coupled}
c_j+\sum_{k\neq j}D_{jj}^{-1}D_{jk}c_k=D_{jj}^{-1}y_j.
\end{equation}
Note that the right-hand side of \eqref{eq:coupled} is computed from the available samples only.

To estimate the sum in \eqref{eq:coupled}, we need to know in advance that the missing samples decay. Since $g$ is a Schwartz function, we have $|g(x)|\leq C_g(1+|x|)^{-6}$, and since $a_{jl}\geq N_j/2$, this gives
\begin{equation}\label{eq:decay}
|g(\sqrt{a_{jl}})|\leq C_ga_{jl}^{-3}\leq8C_gN_j^{-3}.
\end{equation}
Here we need a power larger than two, since in \eqref{eq:missing} each missing sample $g(\sqrt{a_{jl}})$ is multiplied by the function $b_{a_{jl}}$, for which the first estimate in \eqref{eq:global} gives only the bound $CN_j^2$. Of course, the constant $C_g$ depends on the unknown function $g$. Our aim is to replace it by a quantity computed from the available samples, and we will use \eqref{eq:decay} only to know that some finite bound exists. The following lemma shows that the contribution of the other blocks in \eqref{eq:coupled} is small.

\begin{lemma}\label{lem:cross}
If $J$ is sufficiently large, then for all vectors $u_k\in\C^{K_k}$, $k\geq J$, with
\[
\beta=\sup_{k\geq J}N_k^3\|u_k\|_\infty<\infty
\]
we have
\begin{equation}\label{eq:cross}
\sum_{k\neq j}\|D_{jj}^{-1}D_{jk}u_k\|_\infty\leq\frac12\beta N_j^{-3},\qquad j\geq J.
\end{equation}
\end{lemma}

\begin{proof}
Fix $j\geq J$. The sum in \eqref{eq:cross} is taken over the later blocks $k>j$ and over the earlier blocks $J\leq k<j$, and we consider these two cases separately. In both cases we use that $\|D_{jj}^{-1}\|_\infty\leq N_j^{1/4}$ by Theorem~\ref{thm:block} and that $\|u_k\|_\infty\leq\beta N_k^{-3}$ by the definition of $\beta$.

First, let $k>j$. By the first estimate in \eqref{eq:global}, each of the $K_k$ entries in a row of $D_{jk}$ is at most $C(1+a_{kl})^2\leq CN_k^2$ in absolute value. Thus,
\[
\|D_{jj}^{-1}D_{jk}u_k\|_\infty\leq N_j^{1/4}\cdot CK_kN_k^2\cdot\beta N_k^{-3}=\beta N_j^{-3}\left(CK_kN_j^{13/4}N_k^{-1}\right).
\]
Here the small factor $N_k^{-1}$ comes from the decay of $u_k$. Now we use that the scales are far apart. Since $j<k$, we have $N_j\leq N_{k-1}=N_k^{1/k}$, and so
\[
CK_kN_j^{13/4}\leq CK_kN_k^{\frac{13}{4k}}\leq N_k^{1/2}
\]
for all $k>J$ if $J$ is sufficiently large, since $\frac{13}{4k}\to0$ and $K_k=O(\log^2N_k)$. Hence the factor in the brackets is at most $N_k^{-1/2}$, i.e.
\[
\|D_{jj}^{-1}D_{jk}u_k\|_\infty\leq\beta N_j^{-3}N_k^{-1/2},\qquad k>j.
\]

Second, let $J\leq k<j$. Since $\sqrt{m_{ji}}\geq\sqrt{N_j}$, the second estimate in \eqref{eq:global} gives
\[
|b_{a_{kl}}(\sqrt{m_{ji}})|\leq C(1+a_{kl})^\gamma(1+\sqrt{m_{ji}})^{-8}\leq CN_k^\gamma N_j^{-4},
\]
and there are $K_k$ entries in a row of $D_{jk}$. Thus,
\[
\|D_{jj}^{-1}D_{jk}u_k\|_\infty\leq N_j^{1/4}\cdot CK_kN_k^\gamma N_j^{-4}\cdot\beta N_k^{-3}=\beta N_j^{-3}\left(CK_kN_k^{\gamma-3}N_j^{-3/4}\right).
\]
Here the small factor comes from evaluating $b_{a_{kl}}$ far away from its own node. Since $k<j$, we have $K_k\leq K_j$ and $N_k\leq N_{j-1}=N_j^{1/j}$, and so
\[
CK_kN_k^{\gamma-3}\leq CK_jN_j^{\frac{\gamma-3}{j}}\leq N_j^{1/4}
\]
for all $j>J$ if $J$ is sufficiently large, since $\frac{\gamma-3}{j}\to0$ and $K_j=O(\log^2N_j)$. Hence the factor in the brackets is at most $N_j^{-1/2}$, and since $N_j\geq N_k$, it is also at most $N_k^{-1/2}$, i.e.
\[
\|D_{jj}^{-1}D_{jk}u_k\|_\infty\leq\beta N_j^{-3}N_k^{-1/2},\qquad J\leq k<j.
\]

We see that the same bound holds for all $k\neq j$. Summing it over $k$ we obtain \eqref{eq:cross}, as $\sum_{k\geq J}N_k^{-1/2}=\sum_{k\geq J}2^{-k!/2}\leq\frac12$ for $J\geq3$.
\end{proof}

From now on we fix $J$ so large that Lemma~\ref{lem:nodes}, Theorem~\ref{thm:block} and Lemma~\ref{lem:cross} apply to all the scales $N_j$, $j\geq J$. Note that this choice depends only on the nodes and on the functions $b_n$, so it works for every $g$.

The available samples of $g$ are its values at the points $\sqrt n$, where $n\geq0$ is an integer which does not belong to $\cD$, and at the points $\sqrt m$, $m\in\Mnew$. We denote the set of their indices by
\begin{equation}\label{eq:indices}
\cI=(\Z_{\geq0}\setminus\cD)\cup\Mnew,
\end{equation}
so that $(g(\sqrt t))_{t\in\cI}$ is the list of the available samples of $g$. We will bound the missing samples by the weighted sum
\[
Q(g)=\sum_{t\in\cI}(1+t)^\gamma|g(\sqrt t)|
\]
of the available ones. Since $g$ is a Schwartz function and $\cI\subset\frac12\Z_{\geq0}$, we have $Q(g)<\infty$. The weight $(1+t)^\gamma$ matches the growth of $b_n$ in \eqref{eq:global}.

\begin{lemma}\label{lem:data}
There is a constant $C$, independent of $g$ and $j$, such that
\[
\max_{0\leq l<K_j}|g(\sqrt{a_{jl}})|\leq CN_j^{-3}Q(g),\qquad j\geq J.
\]
\end{lemma}

\begin{proof}
We first estimate the vector $y_j$. By \eqref{eq:missing}, its entries are the numbers
\[
y(m)=g(\sqrt m)-\sum_{n\notin\cD}g(\sqrt n)b_n(\sqrt m),\qquad m=m_{ji},\ 0\leq i<K_j.
\]
For such a new index $m\geq N_j$ we have
\[
|g(\sqrt m)|\leq(1+m)^{-\gamma}Q(g)\leq N_j^{-4}Q(g),
\]
since $\gamma\geq4$. For the old indices, the second estimate in \eqref{eq:global} gives
\[
\sum_{n\notin\cD}|g(\sqrt n)||b_n(\sqrt m)|\leq CN_j^{-4}\sum_{n\notin\cD}(1+n)^\gamma|g(\sqrt n)|\leq CN_j^{-4}Q(g).
\]
Therefore, every entry of $y_j$ is at most $(1+C)N_j^{-4}Q(g)$ in absolute value. Since $\|D_{jj}^{-1}\|_\infty\leq N_j^{1/4}$, we get
\begin{equation}\label{eq:known}
\|D_{jj}^{-1}y_j\|_\infty\leq N_j^{1/4}\cdot(1+C)N_j^{-4}Q(g)\leq(1+C)N_j^{-3}Q(g).
\end{equation}

Now, recall that $c_j=\left(g(\sqrt{a_{jl}})\right)_l$ is the vector of the missing samples of $g$ in the block $j$, so that
\[
\|c_j\|_\infty=\max_{0\leq l<K_j}|g(\sqrt{a_{jl}})|
\]
is the quantity which we have to estimate. Let $\beta=\sup_{j\geq J}N_j^3\|c_j\|_\infty$. By \eqref{eq:decay} we know that $\beta\leq8C_g<\infty$. Using \eqref{eq:coupled}, \eqref{eq:known} and Lemma~\ref{lem:cross} with $u_k=c_k$, we obtain
\[
\|c_j\|_\infty\leq\|D_{jj}^{-1}y_j\|_\infty+\sum_{k\neq j}\|D_{jj}^{-1}D_{jk}c_k\|_\infty\leq\left((1+C)Q(g)+\frac\beta2\right)N_j^{-3}
\]
for every $j\geq J$. Taking the supremum over $j$ gives $\beta\leq(1+C)Q(g)+\frac\beta2$, and so $\beta\leq2(1+C)Q(g)$. By the definition of $\beta$, this means that
\[
\max_{0\leq l<K_j}|g(\sqrt{a_{jl}})|=\|c_j\|_\infty\leq2(1+C)N_j^{-3}Q(g),\qquad j\geq J,
\]
which concludes the proof.
\end{proof}

Lemma~\ref{lem:data} bounds each missing sample by the available ones. By means of the Hahn--Banach theorem, we now turn this bound into a formula which recovers the missing samples.

\begin{theorem}\label{thm:recovery}
For every $j\geq J$ and $0\leq l<K_j$ there are numbers $r_{jl}(t)$, $t\in\cI$, such that
\begin{equation}\label{eq:coef}
|r_{jl}(t)|\leq CN_j^{-3}(1+t)^\gamma
\end{equation}
with the constant $C$ from Lemma~\ref{lem:data}, and for every Fourier-invariant Schwartz function $g$
\begin{equation}\label{eq:recovery}
g(\sqrt{a_{jl}})=\sum_{t\in\cI}g(\sqrt t)r_{jl}(t),
\end{equation}
where the series converges absolutely.
\end{theorem}

\begin{proof}
To find the coefficient of $g(\sqrt t)$, we would like to consider the list of samples in which the entry with the index $t$ is equal to one and all the other entries are zero. However, there may be no Fourier-invariant Schwartz function which produces such a list. For this reason we introduce the weighted $\ell^1$ space
\[
X=\left\{z=(z_t)_{t\in\cI}:\|z\|_X=\sum_{t\in\cI}(1+t)^\gamma|z_t|<\infty\right\}
\]
and its subspace $Y$ of the lists $(g(\sqrt t))_{t\in\cI}$ which come from Fourier-invariant Schwartz functions $g$. The weight is the same as in Lemma~\ref{lem:data}, so that the norm of the list of the available samples of $g$ in $X$ is $Q(g)$.

Fix $j$ and $l$, and define a functional $\varphi$ on $Y$ by
\[
\varphi\bigl((g(\sqrt t))_{t\in\cI}\bigr)=g(\sqrt{a_{jl}}).
\]
It is well defined, i.e. the value $g(\sqrt{a_{jl}})$ depends only on the list of the available samples of $g$. Indeed, if two Fourier-invariant Schwartz functions $g_1$ and $g_2$ have the same list of available samples, then all the available samples of the function $g_1-g_2$ are equal to zero, so that $Q(g_1-g_2)=0$, and Lemma~\ref{lem:data} applied to $g_1-g_2$ gives $g_1(\sqrt{a_{jl}})=g_2(\sqrt{a_{jl}})$. It is linear, since both the list of the available samples and the value $g(\sqrt{a_{jl}})$ depend linearly on $g$, and by Lemma~\ref{lem:data}
\[
|\varphi(z)|\leq CN_j^{-3}\|z\|_X,\qquad z\in Y.
\]
By the Hahn--Banach theorem, there is a linear functional $\tilde\varphi$ on $X$ which is equal to $\varphi$ on $Y$ and satisfies the same inequality for all $z\in X$.

Let $e_t\in X$ be the list with one at the position $t$ and zeros elsewhere, and set $r_{jl}(t)=\tilde\varphi(e_t)$. Since $\|e_t\|_X=(1+t)^\gamma$, we get \eqref{eq:coef}. Now, for any $z\in X$ the series $\sum_tz_te_t$ converges to $z$ in $X$, as the norm of the remainder is the tail of the series defining $\|z\|_X$. Applying $\tilde\varphi$ to this series for the list of the available samples of $g$, we obtain
\[
g(\sqrt{a_{jl}})=\sum_{t\in\cI}g(\sqrt t)\tilde\varphi(e_t),
\]
which is \eqref{eq:recovery}. The series converges absolutely by \eqref{eq:coef}, since $Q(g)<\infty$.
\end{proof}

We choose one such extension for each missing sample and keep these choices fixed. Note that the coefficients $r_{jl}(t)$ do not depend on $g$: only the samples $g(\sqrt t)$ change when we change the function.

We can now state the result of our construction for Fourier-invariant functions. Let $g$ be a Fourier-invariant Schwartz function. The formula \eqref{eq:invariant} recovers $g$ from the samples $g(\sqrt n)$, $n\geq0$, and by Theorem~\ref{thm:recovery} each of the missing samples $g(\sqrt{a_{jl}})$ is in turn recovered from the available samples $g(\sqrt t)$, $t\in\cI$. Substituting \eqref{eq:recovery} into the terms of \eqref{eq:invariant} with the missing samples, we obtain
\begin{equation}\label{eq:newformula}
g(x)=\sum_{n\notin\cD}g(\sqrt n)b_n(x)+\sum_{j\geq J}\sum_{l=0}^{K_j-1}\Bigl(\sum_{t\in\cI}g(\sqrt t)r_{jl}(t)\Bigr)b_{a_{jl}}(x).
\end{equation}
The right-hand side contains only the available samples, and the functions $b_n$ and the numbers $r_{jl}(t)$ do not depend on $g$. In other words, \eqref{eq:newformula} is an interpolation formula for Fourier-invariant Schwartz functions which uses only the samples $g(\sqrt t)$, $t\in\cI$. All the series in \eqref{eq:newformula} converge absolutely in the uniform norm. For the first sum this was noted in Section~\ref{sec:missing}. For the second sum, we have $\|b_{a_{jl}}\|_\infty\leq CN_j^2$ by the first estimate in \eqref{eq:global} and $|r_{jl}(t)|\leq CN_j^{-3}(1+t)^\gamma$ by \eqref{eq:coef}. Hence the term with the indices $j$, $l$ and $t$ has uniform norm at most $CN_j^{-1}(1+t)^\gamma|g(\sqrt t)|$, and the sum of these bounds over all $j$, $l$ and $t$ is $CQ(g)\sum_{j\geq J}K_j/N_j<\infty$.

Compared to \eqref{eq:invariant}, for every $j\geq J$ the formula \eqref{eq:newformula} does not use the $K_j$ samples with the indices $a_{jl}$, which are slightly smaller than $N_j$, and it uses instead the $K_j$ samples with the indices $m_{ji}$, which are slightly larger than $N_j$. Since the blocks $k<j$ lie below $N_j$ and the blocks $k>j$ lie above $N_j$, this means that among the samples at the points $\sqrt t$ with $t\leq N_j$ the formula \eqref{eq:newformula} uses exactly $K_j$ samples fewer than \eqref{eq:invariant}. In the next section we will see that a similar count holds for arbitrary Schwartz functions, and this will give the deficit in Theorem~\ref{thm:main}.

\section{Proof of Theorem~\ref{thm:main}}\label{sec:proof1}

In the previous section we obtained the formula \eqref{eq:newformula}, which recovers every Fourier-invariant Schwartz function $g$ from its samples $g(\sqrt t)$, $t\in\cI$, where the set $\cI$ of the indices of the available samples is defined in \eqref{eq:indices}. In this section, we pass to arbitrary Schwartz functions and prove Theorem~\ref{thm:main}. We begin by rewriting the interpolation formula of Radchenko and Viazovska for arbitrary Schwartz functions in a form which uses only the values of $f$ and $\hat f$. Recall that by \cite[Thm.~7]{RV} there are odd Schwartz functions $d_0^+$ and $c_n$ such that for any odd Schwartz function $f$
\begin{equation}\label{eq:odd}
f(x)=d_0^+(x)\frac{f'(0)+i\hat f'(0)}{2}+\sum_{n=1}^{\infty}c_n(x)\frac{f(\sqrt n)}{\sqrt n}-\sum_{n=1}^{\infty}\hat c_n(x)\frac{\hat f(\sqrt n)}{\sqrt n}.
\end{equation}
As in the case of \eqref{eq:even}, this formula holds for complex-valued functions as well. The function $d_0^+$ is elementary, namely
\[
d_0^+(x)=\frac{\sin(\pi x^2)}{\sinh(\pi x)},\quad x\neq0,\qquad d_0^+(0)=0,
\]
see \cite[\S~8]{RV}. It vanishes at all the points $\pm\sqrt n$, $n\geq0$, together with its Fourier transform, and, as noted there, every Schwartz function with this property is a multiple of $d_0^+$. Hence the values of $f$ and $\hat f$ at the points $\pm\sqrt n$ do not determine $f$, and this is why \eqref{eq:odd} contains the derivatives of $f$ and $\hat f$ at the origin. Kulikov's theorem permits derivatives, but we want our construction to use values alone. A formula for odd Schwartz functions which uses only values was obtained by Cassese and Ramos \cite[Thm.~3.2]{CR} by means of a perturbation argument, in which the derivatives are replaced by the values of $f$ and $\hat f$ at a point close to the origin. For our purposes an elementary version of this idea is sufficient: we replace the derivatives by the value of $f$ at one additional point, at which $d_0^+$ does not vanish.

\begin{lemma}\label{lem:baseline}
There are Schwartz functions $A_0$, $B_0$, $A_n^{\pm}$, $B_n^{\pm}$, $n\geq1$, such that for every $f\in\Sch(\R)$
\begin{equation}\label{eq:baseline}
f(x)=\frac{d_0^+(x)}{d_0^+(\frac12)}f(\tfrac12)+A_0(x)f(0)+B_0(x)\hat f(0)+\sum_{n=1}^{\infty}\sum_{\sigma=\pm1}\left(A_n^\sigma(x)f(\sigma\sqrt n)+B_n^\sigma(x)\hat f(\sigma\sqrt n)\right),
\end{equation}
where the signs of the coefficient functions correspond to the signs of the sample points and the series converges absolutely in the uniform norm. Moreover,
\begin{equation}\label{eq:baselinebound}
\|A_n^\sigma\|_\infty+\|B_n^\sigma\|_\infty\leq C(1+n)^2.
\end{equation}
\end{lemma}

\begin{proof}
Let $f\in\Sch(\R)$. We apply \eqref{eq:even} to the even part $f_e(x)=\frac12(f(x)+f(-x))$ and \eqref{eq:odd} to the odd part $f_o(x)=\frac12(f(x)-f(-x))$ of $f$. Since the Fourier transform of $f_e$ is the even part of $\hat f$, the Fourier transform of $f_o$ is the odd part of $\hat f$, and the derivative of an even function vanishes at the origin, we obtain
\begin{equation}\label{eq:Jeta}
f(x)=\cJ f(x)+\frac{f'(0)+i\hat f'(0)}{2}\,d_0^+(x),
\end{equation}
where
\begin{align*}
\cJ f(x)={}&a_0(x)f(0)+\hat a_0(x)\hat f(0)\\
&+\sum_{n=1}^{\infty}\sum_{\sigma=\pm1}\left(\frac12\Big(a_n(x)+\sigma\frac{c_n(x)}{\sqrt n}\Big)f(\sigma\sqrt n)+\frac12\Big(\hat a_n(x)-\sigma\frac{\hat c_n(x)}{\sqrt n}\Big)\hat f(\sigma\sqrt n)\right),
\end{align*}
see also \cite[eq.~(16)]{CR}. Here $\cJ f$ contains all the terms with the values of $f$ and $\hat f$. To estimate its coefficient functions, recall from \cite{RV} that $a_n=\frac12(b_n^++b_n^-)$, $\hat a_n=\frac12(b_n^+-b_n^-)$, $c_n=\frac12(d_n^++d_n^-)$ and $\hat c_n=-\frac i2(d_n^+-d_n^-)$, where $|b_n^{\pm}(x)|=O(n^2)$ by \cite[Thm.~4]{RV} and $|d_n^{\pm}(x)|=O(n^{5/2})$ by \cite[Thm.~6]{RV}, uniformly in $x$. Since $c_n$ and $\hat c_n$ are divided by $\sqrt n$, all the coefficient functions of $\cJ f$ are Schwartz functions with uniform norms at most $C(1+n)^2$.

It remains to express the derivatives at the origin by the values of $f$ and $\hat f$. We have $d_0^+(\frac12)=\sin(\pi/4)/\sinh(\pi/2)\neq0$, and so evaluating \eqref{eq:Jeta} at the point $x=\frac12$ gives
\[
\frac{f'(0)+i\hat f'(0)}{2}=\frac{f(\frac12)-\cJ f(\frac12)}{d_0^+(\frac12)},
\]
and substituting this back into \eqref{eq:Jeta} we get
\[
f(x)=\frac{d_0^+(x)}{d_0^+(\frac12)}f(\tfrac12)+\cJ f(x)-\frac{d_0^+(x)}{d_0^+(\frac12)}\cJ f(\tfrac12).
\]
This is \eqref{eq:baseline}, where each coefficient function $\phi$ of $\cJ f$ is replaced by $\phi-\frac{\phi(\frac12)}{d_0^+(\frac12)}d_0^+$. Since $|\phi(\frac12)|\leq\|\phi\|_\infty$, the uniform norm of the new function is at most $\bigl(1+\|d_0^+\|_\infty/d_0^+(\frac12)\bigr)\|\phi\|_\infty$, which proves \eqref{eq:baselinebound}. Finally, the series converges absolutely in the uniform norm, since the samples of $f$ and $\hat f$ decay rapidly.
\end{proof}

Note that the additional sample $f(\frac12)$ adds one to the number of samples in $[-R,R]$ for every $R$ considered below. We are now prepared to prove Theorem~\ref{thm:main}.

\begin{proof}[Proof of Theorem~\ref{thm:main}]
Let $f\in\Sch(\R)$ and let
\[
g(x)=f(x)+f(-x)+\hat f(x)+\hat f(-x).
\]
Since the Fourier transform of $\hat f$ is $f(-x)$, the Fourier transform permutes these four terms, and so $g$ is a Fourier-invariant Schwartz function. For $t>0$ the value $g(\sqrt t)$ is the sum of the four samples of $f$ and $\hat f$ at the points $\pm\sqrt t$, and $g(0)=2(f(0)+\hat f(0))$.

Recall from Section~\ref{sec:many} that $\cD$ is the set of the deleted indices $a_{jl}$ and $\Mnew$ is the set of the new indices $m_{ji}$, where $j\geq J$ and $0\leq i,l<K_j$. The numbers $a_{jl}$ are integers slightly smaller than $N_j=2^{j!}$, and the numbers $m_{ji}$ are half-integers slightly larger than $N_j$. For Fourier-invariant functions we deleted the samples $g(\sqrt a)$, $a\in\cD$, and added the samples $g(\sqrt m)$, $m\in\Mnew$. For the function $f$ we do the following. For every $a\in\cD$ we delete only the sample $f(\sqrt a)$, so that the three samples $f(-\sqrt a)$, $\hat f(\sqrt a)$ and $\hat f(-\sqrt a)$ are still available, and for every new index $m\in\Mnew$ we add all four samples at the points $\pm\sqrt m$. Then all the values $g(\sqrt t)$, $t\in\cI$, are computed from the available samples of $f$ and $\hat f$, and applying Theorem~\ref{thm:recovery} to the function $g$ we get
\begin{equation}\label{eq:recoverf}
f(\sqrt{a_{jl}})=\sum_{t\in\cI}g(\sqrt t)r_{jl}(t)-f(-\sqrt{a_{jl}})-\hat f(\sqrt{a_{jl}})-\hat f(-\sqrt{a_{jl}}).
\end{equation}
In this way, each missing sample of $f$ is recovered from the available ones.

In the formula \eqref{eq:baseline} from Lemma~\ref{lem:baseline} the missing samples appear in the terms $A_a^+(x)f(\sqrt a)$, $a\in\cD$. We substitute \eqref{eq:recoverf} into these terms, and we see that the function which multiplies $g(\sqrt t)$ should be
\[
W_t(x)=\sum_{j\geq J}\sum_{l=0}^{K_j-1}r_{jl}(t)A_{a_{jl}}^+(x).
\]
By \eqref{eq:coef} we have $|r_{jl}(t)|\leq CN_j^{-3}(1+t)^\gamma$, while $\|A_{a_{jl}}^+\|_\infty\leq CN_j^2$ by \eqref{eq:baselinebound}. This leaves $N_j^{-1}$ for each of the $K_j$ terms of the block $j$, and so
\begin{equation}\label{eq:Wconv}
\sum_{j\geq J}\sum_{l=0}^{K_j-1}|r_{jl}(t)|\|A_{a_{jl}}^+\|_\infty\leq C(1+t)^\gamma\sum_{j\geq J}\frac{K_j}{N_j}<\infty.
\end{equation}
Thus, the series defining $W_t$ converges uniformly, $W_t$ is a bounded continuous function and $\|W_t\|_\infty\leq C(1+t)^\gamma$. Multiplying \eqref{eq:Wconv} by $|g(\sqrt t)|$ and summing over $t\in\cI$, we get
\begin{align*}
\sum_{t\in\cI}\sum_{j\geq J}\sum_{l=0}^{K_j-1}|g(\sqrt t)||r_{jl}(t)|\|A_{a_{jl}}^+\|_\infty&\leq C\sum_{t\in\cI}(1+t)^\gamma|g(\sqrt t)|\sum_{j\geq J}\frac{K_j}{N_j}\\
&=CQ(g)\sum_{j\geq J}\frac{K_j}{N_j}<\infty.
\end{align*}
This means that the series over $t$, $j$ and $l$ converges absolutely in the uniform norm, and so we can change the order of summation. Multiplying \eqref{eq:recoverf} by $A_{a_{jl}}^+(x)$ and summing over $j$ and $l$, we therefore obtain
\begin{equation}\label{eq:lifted}
\sum_{a\in\cD}A_a^+(x)f(\sqrt a)=\sum_{t\in\cI}g(\sqrt t)W_t(x)-\sum_{a\in\cD}A_a^+(x)\bigl(f(-\sqrt a)+\hat f(\sqrt a)+\hat f(-\sqrt a)\bigr).
\end{equation}
Here the last series converges absolutely in the uniform norm by \eqref{eq:baselinebound}, since the samples of $f$ and $\hat f$ decay rapidly. Since each $g(\sqrt t)$ is a sum of at most four available samples, replacing the terms with the missing samples in \eqref{eq:baseline} by the right-hand side of \eqref{eq:lifted} we obtain a formula of the form \eqref{eq:formula} with
\begin{align*}
\Lambda&=\bigl(\{0,\tfrac12\}\cup\{\pm\sqrt n:n\geq1\}\cup\{\pm\sqrt m:m\in\Mnew\}\bigr)\setminus\{\sqrt a:a\in\cD\},\\
M&=\{0\}\cup\{\pm\sqrt n:n\geq1\}\cup\{\pm\sqrt m:m\in\Mnew\}.
\end{align*}
The functions $\cA_\lambda$, $\cB_\mu$ are as follows. For an integer $n\geq1$ which does not belong to $\cD$, each of the four samples at $\pm\sqrt n$ gets the function $W_n$ in addition to its coefficient function from \eqref{eq:baseline}. For $a\in\cD$, the function $A_a^+$ is subtracted from the coefficient functions of the three remaining samples, which become $A_a^--A_a^+$, $B_a^+-A_a^+$ and $B_a^--A_a^+$. For a new index $m\in\Mnew$, all four samples have the coefficient function $W_m$. At the origin we add $2W_0$ to both $A_0$ and $B_0$, since $g(0)=2(f(0)+\hat f(0))$. Finally, the sample $f(\frac12)$ keeps its coefficient function $d_0^+(x)/d_0^+(\frac12)$. All these functions are bounded, continuous and independent of $f$, and the series in \eqref{eq:formula} converge absolutely in the uniform norm, since each sample decays rapidly and there are at most four samples for each index. By \eqref{eq:baselinebound} and the bound for $W_t$, the coefficient function of a sample with index $t$ has uniform norm at most $C(1+t)^\gamma$. Since $t$ is the square of the sample point, we can take $P=2\gamma$.

Let us now count the samples. The points of $\Lambda$ and $M$ other than $\frac12$ are of the form $\pm\sqrt t$, where $t$ is either a non-negative integer or one of the new indices, which are half-integers. For every $R>0$ there are at most $2R^2+1$ such numbers $t\leq R^2$, and so each of the sets $\Lambda$ and $M$ has at most $4R^2+3$ points in $[-R,R]$. Thus, these sets are locally finite and $n_\Lambda(R)+n_M(R)\leq C(1+R)^2$. Together with the bound for the coefficient functions, this proves the second part of the theorem.

To prove the third part, let $R_j=(N_j+\frac14)^{1/2}$. The formula \eqref{eq:baseline} has $4N_j+3$ samples in $[-R_j,R_j]$: four for each integer $1\leq n\leq N_j$, two at the origin and one at the point $\frac12$. Let us see how this number changes. For an earlier block $k<j$ we have $m_{ki}\leq N_k+N_k^{1/16}<N_j$, so the whole block lies inside, $K_k$ samples are removed and $4K_k$ samples are added. For the block $j$, all the deleted indices are smaller than $N_j$ and all the new indices are larger than $N_j+2$, so $K_j$ samples are removed and none is added. For a later block $k>j$ we have $a_{kl}\geq N_k/2>N_j+\frac14$, and nothing changes. Thus,
\[
n_\Lambda(R_j)+n_M(R_j)=4N_j+3-K_j+3\sum_{J\leq k<j}K_k,
\]
and since $4R_j^2=4N_j+1$,
\begin{equation}\label{eq:count}
4R_j^2-n_\Lambda(R_j)-n_M(R_j)=K_j-3\sum_{J\leq k<j}K_k-2.
\end{equation}
By \eqref{eq:size} we have $K_j=\bigl\lfloor\frac{(j!\log2)^2}{512\pi^2}\bigr\rfloor\geq j^2K_{j-1}$, as $j^2K_{j-1}$ is an integer not exceeding $\frac{(j!\log2)^2}{512\pi^2}$. In particular $K_k\leq\frac14K_{k+1}$, and so $\sum_{J\leq k<j}K_k\leq2K_{j-1}\leq2K_j/j^2$. This means that the right-hand side of \eqref{eq:count} is $(1+o(1))K_j$. Since $K_j=\frac{(\log N_j)^2}{512\pi^2}+O(1)$ and $\log(4R_j^2)=\log N_j+O(1)$, we obtain
\[
4R_j^2-n_\Lambda(R_j)-n_M(R_j)=\left(\frac{1}{512\pi^2}+o(1)\right)\log^2(4R_j^2),\qquad j\to\infty.
\]

It remains to show that the formula holds for compactly supported functions $f\in C^L(\R)$, where $L>P+2$ is an integer. Fix a bounded interval $I$ and let $f\in C^L(\R)$ be supported in $I$. Integration by parts gives
\[
|\hat f(\mu)|\leq C_I\|f\|_{C^L}(1+|\mu|)^{-L},\qquad\|f\|_{C^L}=\max_{0\leq k\leq L}\|f^{(k)}\|_\infty.
\]
By the second part of the theorem, there are at most $C4^k$ points $\mu\in M$ with $2^k\leq1+|\mu|<2^{k+1}$, and for each of them the term $\hat f(\mu)\cB_\mu$ has uniform norm at most $C_I\|f\|_{C^L}2^{k(P-L)}$. Therefore, the sum of the uniform norms of these terms is at most $C_I\|f\|_{C^L}2^{k(P+2-L)}$, which is summable over $k\geq0$, as $L>P+2$. Moreover, only finitely many points of $\Lambda$ lie in $I$. This means that both sides of \eqref{eq:formula} are continuous with respect to the norm $\|\cdot\|_{C^L}$ on the space of functions from $C^L(\R)$ supported in $I$. Since \eqref{eq:formula} holds for smooth functions supported in $I$, which are Schwartz functions, and since every compactly supported function from $C^L(\R)$ is a limit in the norm $\|\cdot\|_{C^L}$ of smooth functions supported in a fixed bounded interval, the formula holds for all compactly supported $f\in C^L(\R)$, which concludes the proof.
\end{proof}

\section{Density of stable sampling in the Fourier symmetric Sobolev space}\label{sec:sobolev}

In this section, we prove Theorem~\ref{thm:sobolev}: if the samples control the function in a stable way, then the deficit is at most of order $\log(4RT)$.

Recall that the Fourier symmetric Sobolev space $\cH$ consists of all functions $f\in L^2(\R)$ such that
\[
\|f\|_{\cH}^2=\int_\R|f(x)|^2(1+x^2)dx+\int_\R|\hat f(\xi)|^2(1+\xi^2)d\xi<\infty,
\]
and that a pair $(\Lambda,M)$ of subsets of $\R$ is a stable sampling pair for $\cH$ if there are constants $A,B>0$ such that
\begin{equation*}
A\|f\|_{\cH}^2\leq\sum_{\lambda\in\Lambda}(1+|\lambda|)|f(\lambda)|^2+\sum_{\mu\in M}(1+|\mu|)|\hat f(\mu)|^2\leq B\|f\|_{\cH}^2\tag{\ref{eq:frame}}
\end{equation*}
for every $f\in\cH$.

We begin with some remarks on the space $\cH$ and on this definition. Since the Fourier transform of $\hat f$ is $f(-x)$, the Fourier transform maps $\cH$ onto itself and $\|\hat f\|_{\cH}=\|f\|_{\cH}$. Moreover, since the Fourier transform of $f'$ is $2\pi i\xi\hat f(\xi)$, Plancherel's theorem gives
\begin{equation}\label{eq:Hderiv}
\|f\|_{\cH}^2=\int_\R|f(x)|^2(2+x^2)dx+\frac{1}{4\pi^2}\int_\R|f'(x)|^2dx,
\end{equation}
so that $\cH$ consists of all absolutely continuous functions $f$ on $\R$ for which the right-hand side of \eqref{eq:Hderiv} is finite. By the Cauchy--Schwarz inequality, for $f\in\cH$ we have
\[
|f(x)|\leq\int_\R|\hat f(\xi)|d\xi\leq\left(\int_\R\frac{d\xi}{1+\xi^2}\right)^{1/2}\left(\int_\R|\hat f(\xi)|^2(1+\xi^2)d\xi\right)^{1/2}\leq\sqrt\pi\|f\|_{\cH},
\]
and the same is true for $\hat f$. Thus, the functions in $\cH$ and their Fourier transforms are continuous, their samples are well defined, and $\cH$ is a reproducing kernel Hilbert space. Its reproducing kernel $K_x$ was found in \cite[Thm.~5]{Z}, and by \cite[Lemma~7]{Z} we have $K_x(x)\sim\pi/|x|$ as $|x|\to\infty$. Since $K_x(x)=\|K_x\|_{\cH}^2$, the norm of the functional $f\mapsto f(x)$ on $\cH$ is comparable to $(1+|x|)^{-1/2}$, which explains the weights in \eqref{eq:frame}. Namely, \eqref{eq:frame} says that the normalized reproducing kernels at the points of $\Lambda$, together with the inverse Fourier transforms of the normalized reproducing kernels at the points of $M$, form a frame in $\cH$ in the sense of Duffin and Schaeffer \cite{DS}. Recall that by \cite[Thm.~1.8]{KNS} with $p=q=2$ and $s=\frac12$, every supercritical pair whose sets are separated is a stable sampling pair for $\cH$. Here, following \cite{KNS}, we say that a set $E\subset\R$ is separated if there is $\rho>0$ such that $(1+\min(|u|,|v|))\,|u-v|\geq\rho$ for any two different points $u,v\in E$. For example, the pair $\Lambda=M=\{\pm\sqrt{an}:n\geq0\}$ with $0<a<1$ is a stable sampling pair for $\cH$. On the other hand, for $a=1$ these are the nodes of the formula of Radchenko and Viazovska, and it was shown in \cite[\S~7]{BBRSS} that the corresponding system of normalized reproducing kernels and their Fourier transforms is not a Riesz basis in the subspace of even functions of $\cH$.

Every stable sampling pair gives rise to an interpolation formula. Indeed, since $f(\lambda)=\langle f,K_\lambda\rangle_{\cH}$ and the Fourier transform is a unitary operator on $\cH$, the condition \eqref{eq:frame} means that the functions $(1+|\lambda|)^{1/2}K_\lambda$, $\lambda\in\Lambda$, together with the inverse Fourier transforms of the functions $(1+|\mu|)^{1/2}K_\mu$, $\mu\in M$, form a frame in $\cH$ with the frame bounds $A$ and $B$. Hence, by the theory of frames \cite{DS}, every $f\in\cH$ can be expanded with respect to the canonical dual frame, which has the frame bounds $B^{-1}$ and $A^{-1}$, so that the norms of its elements are at most $A^{-1/2}$. This gives \eqref{eq:formula} for every $f\in\cH$, where the series converge in $\cH$ and
\[
\|\cA_\lambda\|_{\cH}\leq A^{-1/2}(1+|\lambda|)^{1/2},\qquad\|\cB_\mu\|_{\cH}\leq A^{-1/2}(1+|\mu|)^{1/2},
\]
see also \cite[Cor.~2.2]{KNS}, where this argument is carried out for supercritical pairs. Note that this formula recovers a function from its own samples, but in general it does not interpolate arbitrary data, since a frame need not be a Riesz basis.

Let us check that this formula satisfies the assumptions of Kulikov's theorem, which were listed in the Introduction. Recall that the uniform norm of a function from $\cH$ is at most $\sqrt\pi$ times its norm in $\cH$. Therefore, the series in \eqref{eq:formula} converge not only in $\cH$ but also uniformly, and
\[
\|\cB_\mu\|_\infty\leq\sqrt\pi\,\|\cB_\mu\|_{\cH}\leq\sqrt{\pi/A}\,(1+|\mu|)^{1/2},
\]
so that the functions $\cB_\mu(x)$ are bounded in $x$ and grow at most polynomially in $\mu$. The formula uses no derivatives, and it holds for every compactly supported function from $C^1(\R)$, since by \eqref{eq:Hderiv} such a function belongs to $\cH$. It remains to check that for a stable sampling pair the number of sample points in $[-R,R]$ grows at most polynomially in $R$. Indeed, for $R\geq1$ consider the function $g(x)=e^{-\pi x^2/R^2}$, whose Fourier transform is $\hat g(\xi)=Re^{-\pi R^2\xi^2}$. We have
\[
\|g\|_{\cH}^2=\frac{R}{\sqrt2}\left(2+\frac{R^2}{4\pi}+\frac{1}{4\pi R^2}\right)\leq2R^3
\]
and $|g(\lambda)|^2\geq e^{-2\pi}$ for $|\lambda|\leq R$, and so the right-hand inequality in \eqref{eq:frame} gives $n_\Lambda(R)\leq2e^{2\pi}BR^3$. Applying it to the function $\hat g$, whose Fourier transform is $g$, we get $n_M(R)\leq2e^{2\pi}BR^3$ in the same way. We see that all the assumptions of Kulikov's theorem are satisfied, and \eqref{eq:kulikov} holds for every stable sampling pair for $\cH$. Theorem~\ref{thm:sobolev} says that in this case the square of the logarithm can be removed.

The proof of Theorem~\ref{thm:sobolev} follows the classical argument of Landau \cite{L,L2}. We need a subspace of $\cH$ of dimension $4RT-O(\log(4RT))$ which consists of functions concentrated on the rectangle $[-R,R]\times[-T,T]$. Such a subspace is constructed in Lemma~\ref{lem:conc} from the eigenfunctions of the concentration operator of the classical Paley--Wiener space. If $n_\Lambda(R)+n_M(T)$ were smaller than its dimension, then for some nonzero function $f$ from this subspace all the samples of $f$ in $[-R,R]$ and all the samples of $\hat f$ would vanish, and only the samples of $f$ outside of $[-R,R]$ would remain in \eqref{eq:frame}. In Lemma~\ref{lem:discrete}, we show that these samples are small whenever the function itself is small outside of $[-R,R]$. Here we use that the norm in $\cH$ controls the derivative of $f$. This contradicts the left-hand inequality in \eqref{eq:frame}.

We begin with the concentration. Let $PW_T({1+x^2})$ be the weighted Paley--Wiener space of all functions $f$ whose Fourier transforms are supported in $[-T,T]$ and for which
\[
\int_\R|f(x)|^2(1+x^2)dx<\infty.
\]
For such $f$ we have $\int_\R|\hat f(\xi)|^2(1+\xi^2)d\xi\leq(1+T^2)\int_\R|f(x)|^2dx$, and so $PW_T({1+x^2})$ is a subspace of $\cH$. It is a Hilbert space with the norm of $L^2(\R,(1+x^2)dx)$, and its concentration operator $W_R$, which is defined by
\[
\int_\R W_Rf(x)\overline{f(x)}(1+x^2)dx=\int_{-R}^R|f(x)|^2(1+x^2)dx,\qquad f\in PW_T({1+x^2}),
\]
was studied in \cite[\S~4]{Z}. By \cite[Thm.~2]{Z}, for every fixed $0<\varepsilon<1$ the number of eigenvalues of $W_R$ which are larger than $1-\varepsilon$ is $4RT+O(\log R)+O(T)$ as $R,T\to\infty$. If $T$ is comparable to $R$, then the term $O(T)$ is much larger than $\log(4RT)$. It turns out that this term can be removed. By the min--max principle, the following lemma implies that $W_R$ has at least $4RT-\frac2\varepsilon\log(4RT)$ eigenvalues which are not smaller than $1-\varepsilon$. This improves the lower bound in \cite[Thm.~2]{Z}: the error term is of order $\log(4RT)$, and the estimate holds for all $R,T\geq1$. In the proof we reduce the problem to the classical Paley--Wiener space, for which the corresponding estimate is due to Landau \cite{L,L2}.

\begin{lemma}\label{lem:conc}
Let $0<\varepsilon<1$ and $R,T\geq1$. Then there is a subspace $V$ of $PW_T({1+x^2})$ with
\[
\dim V\geq4RT-\frac2\varepsilon\log(4RT)
\]
such that for every $f\in V$ we have
\begin{equation}\label{eq:concV}
\int_{|x|>R}|f(x)|^2(1+x^2)dx\leq\varepsilon\int_\R|f(x)|^2(1+x^2)dx.
\end{equation}
\end{lemma}

\begin{proof}
Let $PW_T$ be the classical Paley--Wiener space of all functions $g\in L^2(\R)$ whose Fourier transforms are supported in $[-T,T]$. We first recall the well-known fact that $PW_T$ contains a large subspace of functions concentrated on $[-R,R]$. We then pass to $PW_T({1+x^2})$: we take the functions $g$ from this subspace for which $g(0)=0$ and divide them by $x$. The condition $g(0)=0$ costs at most one dimension, and we will see that the division by $x$ preserves the concentration estimate.

Let $\lambda_n$ be the eigenvalues, counted with multiplicities, of the concentration operator of $PW_T$, which is defined in the same way as $W_R$, but without the weight $1+x^2$. This is the classical operator of time and frequency limiting, whose eigenfunctions are the prolate spheroidal wave functions \cite{SP}. Its quadratic form is $\int_{-R}^R|g(x)|^2dx$, which lies between $0$ and $\int_\R|g(x)|^2dx$, and so $0\leq\lambda_n\leq1$. This operator maps a function $g$ to the function $\int_{-R}^Rg(y)k(x-y)dy$, where $k(u)=\frac{\sin(2\pi Tu)}{\pi u}$ is the inverse Fourier transform of the indicator function of $[-T,T]$ and $k(0)=2T$. By \cite[eq.~(5) and~(6)]{L2}, see also the proof of \cite[Lemma~1]{L}, we have
\begin{equation}\label{eq:landau}
\sum_n\lambda_n=\int_{-R}^Rk(0)dx=4RT,\qquad\sum_n\lambda_n^2=\int_{-R}^R\int_{-R}^R|k(x-y)|^2dydx.
\end{equation}
Since $\int_\R|k(x-y)|^2dy=2T$ by Plancherel's theorem, it follows that
\[
\sum_n\lambda_n(1-\lambda_n)=\int_{-R}^R\int_{|y|>R}|k(x-y)|^2dydx=2\int_0^{2R}\int_s^\infty|k(u)|^2duds.
\]
Here the parts of the integral over $y>R$ and over $y<-R$ are equal, since the function $k$ is even, and in the first of them we put $s=R-x$ and $u=y-x$. The inner integral is at most $\int_0^\infty|k(u)|^2du=T$, and it is also at most $\int_s^\infty\frac{du}{\pi^2u^2}=\frac{1}{\pi^2s}$, since $|k(u)|\leq\frac{1}{\pi u}$. Using the first bound for $s<\frac{1}{2T}$ and the second one for $s>\frac{1}{2T}$, we get
\begin{equation}\label{eq:plungebound}
\sum_n\lambda_n(1-\lambda_n)\leq2\int_0^{1/(2T)}Tds+2\int_{1/(2T)}^{2R}\frac{ds}{\pi^2s}=1+\frac{2}{\pi^2}\log(4RT)\leq\log(4RT),
\end{equation}
where in the last step we used that $\frac{2}{\pi^2}<\frac14$ and $\log(4RT)\geq\log4>\frac43$.

We now count the eigenvalues. Since $0\leq\lambda_n\leq1$, the sum of those $\lambda_n$ which are at most $1-\varepsilon$ does not exceed $\frac1\varepsilon\sum_n\lambda_n(1-\lambda_n)$, and so the number of eigenvalues larger than $1-\varepsilon$ is at least
\[
\sum_n\lambda_n-\frac1\varepsilon\sum_n\lambda_n(1-\lambda_n)\geq4RT-\frac1\varepsilon\log(4RT)
\]
by \eqref{eq:landau} and \eqref{eq:plungebound}. Let $U$ be the span of the corresponding eigenfunctions. Since these eigenfunctions can be chosen to be orthogonal, every $g\in U$ satisfies $\int_{-R}^R|g(x)|^2dx\geq(1-\varepsilon)\int_\R|g(x)|^2dx$, which can be written as
\begin{equation}\label{eq:concU}
(1-\varepsilon)\int_{|x|>R}|g(x)|^2dx\leq\varepsilon\int_{-R}^R|g(x)|^2dx.
\end{equation}

We now pass to the weighted space. Let $g\in U$ be such that $g(0)=0$, and let
\[
F(\xi)=-2\pi i\int_{-T}^\xi\hat g(t)dt,\qquad|\xi|\leq T.
\]
The function $F$ is absolutely continuous, $F'=-2\pi i\hat g$ almost everywhere, and $F(-T)=0$. Moreover, $F(T)=-2\pi ig(0)=0$ by the Fourier inversion formula. Let
\[
f(x)=\int_{-T}^TF(\xi)e^{2\pi ix\xi}d\xi,\qquad x\in\R,
\]
so that $f\in L^2(\R)$ and the Fourier transform of $f$ is equal to $F$ on $[-T,T]$ and vanishes outside of this interval. Integrating by parts, we get
\[
xf(x)=\frac{1}{2\pi i}\int_{-T}^TF(\xi)\frac{\partial}{\partial\xi}e^{2\pi ix\xi}d\xi=-\frac{1}{2\pi i}\int_{-T}^TF'(\xi)e^{2\pi ix\xi}d\xi=\int_{-T}^T\hat g(\xi)e^{2\pi ix\xi}d\xi=g(x),
\]
where the boundary terms vanish, as $F(-T)=F(T)=0$. In particular, $\int_\R|f(x)|^2x^2dx=\int_\R|g(x)|^2dx<\infty$, and so $f\in PW_T({1+x^2})$.

Let us check that $f$ satisfies \eqref{eq:concV}. Since $g(x)=xf(x)$, for $x\neq0$ we have
\[
|f(x)|^2(1+x^2)=\Bigl(1+\frac{1}{x^2}\Bigr)|g(x)|^2,
\]
and the factor $1+\frac{1}{x^2}$ is at most $1+\frac{1}{R^2}$ for $|x|>R$ and at least $1+\frac{1}{R^2}$ for $0<|x|\leq R$. Therefore, by \eqref{eq:concU},
\begin{align*}
(1-\varepsilon)\int_{|x|>R}|f(x)|^2(1+x^2)dx&\leq(1-\varepsilon)\Bigl(1+\frac{1}{R^2}\Bigr)\int_{|x|>R}|g(x)|^2dx\\
&\leq\varepsilon\Bigl(1+\frac{1}{R^2}\Bigr)\int_{-R}^R|g(x)|^2dx\\
&\leq\varepsilon\int_{-R}^R|f(x)|^2(1+x^2)dx.
\end{align*}
Adding $\varepsilon\int_{|x|>R}|f(x)|^2(1+x^2)dx$ to both sides, we obtain \eqref{eq:concV}.

Finally, let $V$ be the set of all functions $f$ obtained in this way. The function $f$ depends linearly on $g$, and $g$ is determined by $f$, as $g(x)=xf(x)$. Hence $V$ is a subspace of $PW_T({1+x^2})$, and its dimension is equal to the dimension of the space of all $g\in U$ with $g(0)=0$. The latter space is given by one linear equation on $g\in U$, and so
\[
\dim V\geq\dim U-1\geq4RT-\frac1\varepsilon\log(4RT)-1\geq4RT-\frac2\varepsilon\log(4RT),
\]
where in the last step we used that $1<\log4\leq\frac1\varepsilon\log(4RT)$.
\end{proof}

Next, we pass from the function to its samples.

\begin{lemma}\label{lem:discrete}
Let $\Lambda\subset\R$ and $B>0$ be such that
\begin{equation}\label{eq:upperLambda}
\sum_{\lambda\in\Lambda}(1+|\lambda|)|f(\lambda)|^2\leq B\|f\|_{\cH}^2
\end{equation}
for every $f\in\cH$. Then for every $R\geq1$ and every $f\in\cH$ we have
\begin{equation}\label{eq:discrete}
\sum_{\lambda\in\Lambda,\,|\lambda|>R}(1+|\lambda|)|f(\lambda)|^2\leq3(2+4\sqrt2\pi)e^{2\pi}B\|f\|_{\cH}\left(\int_{|x|>R}|f(x)|^2(1+x^2)dx\right)^{1/2}.
\end{equation}
\end{lemma}

\begin{proof}
For $\lambda\in\Lambda$ with $|\lambda|>R$ let $I_\lambda$ be the interval of length $\frac{1}{1+|\lambda|}$ which has $\lambda$ as an endpoint and does not lie between $\lambda$ and the origin, i.e.
\[
I_\lambda=\Bigl[\lambda,\lambda+\frac{1}{1+|\lambda|}\Bigr]\quad\text{for }\lambda>R,\qquad I_\lambda=\Bigl[\lambda-\frac{1}{1+|\lambda|},\lambda\Bigr]\quad\text{for }\lambda<-R.
\]
Hence for $x\in I_\lambda$ we have $|x|\geq|\lambda|>R$.

We first show that every point $x\in\R$ belongs to at most $3e^{2\pi}B$ of the intervals $I_\lambda$. Fix a point $x$ which belongs to at least one of these intervals, and let $b=\frac12(1+|x|)$. Since $|x|>R\geq1$, we have $b>1$. If $x\in I_\lambda$, then
\[
1+|\lambda|\leq2b\leq1+|\lambda|+\frac{1}{1+|\lambda|}\leq2(1+|\lambda|),
\]
and so
\begin{equation}\label{eq:near}
1+|\lambda|\geq b,\qquad|x-\lambda|\leq\frac{1}{1+|\lambda|}\leq\frac1b.
\end{equation}
Consider the function $g(y)=e^{-\pi b^2(y-x)^2}$. Since the number $b$ is determined by $x$, this function depends only on the point $x$, and not on $\lambda$. We have $|g(y)|^2=e^{-2\pi b^2(y-x)^2}$ and $|\hat g(\xi)|^2=b^{-2}e^{-2\pi\xi^2/b^2}$, and so
\[
\|g\|_{\cH}^2=\frac{1}{\sqrt2b}\left(2+x^2+\frac{1}{4\pi b^2}+\frac{b^2}{4\pi}\right)\leq3b.
\]
Here we used that $|x|=2b-1$ and $b>1$, so that the expression in the brackets is at most $(4+\frac{1}{4\pi})b^2\leq3\sqrt2b^2$. Now, let $\lambda$ be such that $x\in I_\lambda$. By \eqref{eq:near}, we have $b|\lambda-x|\leq1$, so that $|g(\lambda)|^2=e^{-2\pi b^2(\lambda-x)^2}\geq e^{-2\pi}$, and $1+|\lambda|\geq b$. Thus, each such $\lambda$ contributes at least $be^{-2\pi}$ to the sum $\sum_{\lambda\in\Lambda}(1+|\lambda|)|g(\lambda)|^2$. On the other hand, by \eqref{eq:upperLambda} applied to the function $g$, this sum is at most $B\|g\|_{\cH}^2\leq3bB$. Therefore, the number of such $\lambda$ is at most
\[
\frac{3bB}{be^{-2\pi}}=3e^{2\pi}B.
\]

Now, let $f\in\cH$. Recall that $f$ is absolutely continuous and $\int_\R|f'(x)|^2dx\leq4\pi^2\|f\|_{\cH}^2$ by \eqref{eq:Hderiv}. For $\lambda\in\Lambda$ with $|\lambda|>R$ and $t\in I_\lambda$ we have
\[
|f(\lambda)|^2-|f(t)|^2=2\re\int_t^\lambda f'(x)\overline{f(x)}dx\leq2\int_{I_\lambda}|f'(x)||f(x)|dx.
\]
We average this inequality over $t\in I_\lambda$ and multiply it by $1+|\lambda|$, which is the reciprocal of the length of $I_\lambda$. This gives
\[
(1+|\lambda|)|f(\lambda)|^2\leq(1+|\lambda|)^2\int_{I_\lambda}|f(x)|^2dx+2(1+|\lambda|)\int_{I_\lambda}|f'(x)||f(x)|dx.
\]
For $x\in I_\lambda$ we have $1+|\lambda|\leq1+|x|\leq\sqrt2(1+x^2)^{1/2}$, and so
\[
(1+|\lambda|)|f(\lambda)|^2\leq2\int_{I_\lambda}|f(x)|^2(1+x^2)dx+2\sqrt2\int_{I_\lambda}|f'(x)||f(x)|(1+x^2)^{1/2}dx.
\]
We sum these inequalities over all $\lambda\in\Lambda$ with $|\lambda|>R$. Since the intervals $I_\lambda$ are contained in the set $\{|x|>R\}$ and every point belongs to at most $3e^{2\pi}B$ of them, we obtain
\[
\sum_{\lambda\in\Lambda,\,|\lambda|>R}(1+|\lambda|)|f(\lambda)|^2\leq3e^{2\pi}B\left(2\delta^2+2\sqrt2\int_{|x|>R}|f'(x)||f(x)|(1+x^2)^{1/2}dx\right),
\]
where $\delta^2=\int_{|x|>R}|f(x)|^2(1+x^2)dx$. By the Cauchy--Schwarz inequality, the last integral is at most
\[
\delta\left(\int_\R|f'(x)|^2dx\right)^{1/2}\leq2\pi\delta\|f\|_{\cH},
\]
and $\delta^2\leq\delta\|f\|_{\cH}$, as $\delta\leq\|f\|_{\cH}$. Thus,
\[
\sum_{\lambda\in\Lambda,\,|\lambda|>R}(1+|\lambda|)|f(\lambda)|^2\leq3(2+4\sqrt2\pi)e^{2\pi}B\delta\|f\|_{\cH},
\]
which is \eqref{eq:discrete}.
\end{proof}

We are now prepared to prove Theorem~\ref{thm:sobolev}.

\begin{proof}[Proof of Theorem~\ref{thm:sobolev}]
Let
\[
\varepsilon=\left(\frac{A}{6(2+4\sqrt2\pi)e^{2\pi}B}\right)^2.
\]
Since \eqref{eq:frame} implies that $A\leq B$, we have $0<\varepsilon<1$. Let $V$ be the subspace from Lemma~\ref{lem:conc} with this $\varepsilon$. We claim that
\begin{equation}\label{eq:sobolevcount}
n_\Lambda(R)+n_M(T)\geq\dim V.
\end{equation}
Assume to the contrary that $n_\Lambda(R)+n_M(T)<\dim V$. The conditions $f(\lambda)=0$ for $\lambda\in\Lambda\cap[-R,R]$ and $\hat f(\mu)=0$ for $\mu\in M\cap[-T,T]$ are $n_\Lambda(R)+n_M(T)$ linear equations on $f\in V$, and so there is a nonzero function $f\in V$ which satisfies all of them. Since the Fourier transform of $f$ is supported in $[-T,T]$, it vanishes at all the other points of $M$ as well. Hence only the points $\lambda\in\Lambda$ with $|\lambda|>R$ remain in \eqref{eq:frame}. Moreover, the right-hand inequality in \eqref{eq:frame} implies \eqref{eq:upperLambda}. Therefore, by the left-hand inequality in \eqref{eq:frame}, Lemma~\ref{lem:discrete} and \eqref{eq:concV}, we have
\begin{align*}
A\|f\|_{\cH}^2&\leq\sum_{\lambda\in\Lambda,\,|\lambda|>R}(1+|\lambda|)|f(\lambda)|^2\\
&\leq3(2+4\sqrt2\pi)e^{2\pi}B\|f\|_{\cH}\left(\varepsilon\int_\R|f(x)|^2(1+x^2)dx\right)^{1/2}\\
&\leq3(2+4\sqrt2\pi)e^{2\pi}B\sqrt\varepsilon\,\|f\|_{\cH}^2=\frac A2\|f\|_{\cH}^2,
\end{align*}
which is impossible for $f\neq0$. This proves \eqref{eq:sobolevcount}, and by Lemma~\ref{lem:conc} we get
\[
n_\Lambda(R)+n_M(T)\geq4RT-\frac2\varepsilon\log(4RT).
\]
Since $\varepsilon$ depends only on $A$ and $B$, so does the constant $C=\frac2\varepsilon$, which concludes the proof.
\end{proof}

Note that the whole loss of order $\log(4RT)$ comes from Lemma~\ref{lem:conc}, i.e. from the eigenvalues of the concentration operator of the classical Paley--Wiener space: the passage from the function to its samples in Lemma~\ref{lem:discrete} does not depend on $R$ and $T$. Note also that the constant obtained in this way is $C=\frac2\varepsilon=72(2+4\sqrt2\pi)^2e^{4\pi}(B/A)^2$, so that it depends only on the ratio $B/A$, and that the right-hand inequality in \eqref{eq:frame} was used only in Lemma~\ref{lem:discrete}. This inequality is a mild assumption: as the proof of \cite[Thm.~1.8]{KNS} shows, it holds whenever the sets $\Lambda$ and $M$ are separated, and so for separated sets only the left-hand inequality in \eqref{eq:frame} is needed.

\begin{remark}
Lemma~\ref{lem:conc} improves the first part of \cite[Thm.~1]{Z}. Indeed, let $R,T\geq1$, $I=[-R,R]$, $J=[-T,T]$, and let $T_{I,J}$ be the time-frequency localization operator on $\cH$ studied in \cite{Z}, for which
\[
\langle T_{I,J}f,f\rangle_{\cH}=\int_I|f(x)|^2(1+x^2)dx+\int_J|\hat f(\xi)|^2(1+\xi^2)d\xi.
\]
Let $V$ be the subspace from Lemma~\ref{lem:conc}. The Fourier transform of every $f\in V$ is supported in $J$, and so by \eqref{eq:concV}
\[
\langle T_{I,J}f,f\rangle_{\cH}=\|f\|_{\cH}^2-\int_{|x|>R}|f(x)|^2(1+x^2)dx\geq(1-\varepsilon)\|f\|_{\cH}^2.
\]
By the min--max principle, $T_{I,J}$ has at least $\dim V\geq4RT-\frac2\varepsilon\log(4RT)$ eigenvalues which are not smaller than $1-\varepsilon$. Since $\varepsilon$ is arbitrary, we see that for every fixed $0<\varepsilon<1$ the operator $T_{I,J}$ has at least $4RT-O(\log(4RT))$ eigenvalues larger than $1-\varepsilon$, while the bound in \cite[Thm.~1]{Z} is $4RT-O(\log R)-O(T)$. In particular, for $R=T$ the error term $O(R)$ is replaced by $O(\log R)$.
\end{remark}

\subsection*{AI declaration}
I started thinking about this problem already in the spring of 2024, expecting back then to improve the $\log^2$ term in Kulikov's result. After failing to do so, I started thinking about proving that it is optimal. Constructing a Fourier interpolation formula by moving the nodes around and the new results of \cite{BBRSS} were the starting point for this, with ChatGPT helping me to fill in the details. The result in the Fourier symmetric Sobolev space is an application of the result of my paper \cite{Z} that I have been aware of since writing it, but ChatGPT proposed a reduction to the classical Paley--Wiener space in the proof of Lemma~\ref{lem:conc} which improved an error bound from \cite{Z} and resulted in the logarithmic error term instead of the previous $O(R)$. I acknowledge the use of Claude in the rewriting of this manuscript, in the literature search and in checking the arguments.

\end{document}